\documentclass[a4paper,fleqn]{cas-dc}

\usepackage{algorithm}
\usepackage{algpseudocode}
\usepackage{float}
\usepackage{enumitem}
\usepackage[authoryear,longnamesfirst]{natbib}
\newtheorem{theorem}{Theorem}
\newtheorem{lemma}[theorem]{Lemma}
\newtheorem{proposition}[theorem]{Proposition}
\newtheorem{cor}[theorem]{Corollary}
\newtheorem{definition}{Definition}
\newtheorem{hypothesis}{Assumption}
\newtheorem{remark}{Remark}
\newproof{proof}{Proof}

\ExplSyntaxOn
\RenewDocumentEnvironment { Abstract } { o }
{
  \group_begin:
  \IfNoValueTF { #1 } { }
  { \tex_gdef:D \abstractname { #1 } }
  \parindent \c_zero_dim
  \box_if_empty:NTF \g_stm_key_box
  { \leftskip = .35 \textwidth }
  {
    \dim_gset:Nn \l_tmpa_dim { \box_ht:N \g_stm_key_box }
    \dim_gadd:Nn \l_tmpa_dim { \box_dp:N \g_stm_key_box }
    \leftskip .35\textwidth
    \hspace*{-.35 \textwidth }
    \noindent\hbox_to_wd:nn { \c_zero_dim } { \box \g_stm_key_box \hss }
    \skip_vertical:n { - \l_tmpa_dim }
  }
  \noindent \abstractname \par
  \skip_vertical:n { -4pt}
  \noindent \rule{.65\textwidth}{.2pt}\par \footnotesize
  \ignorespaces \everypar { \parindent=1.5em }
}
{ \par \group_end: }
\ExplSyntaxOff

\newcommand{\R}{\mathbb{R}}
\newcommand{\E}{\mathbb{E}}
\newcommand{\Ltwo}{\mathbb{L}^2}

\begin{document}
\let\WriteBookmarks\relax
\def\floatpagepagefraction{1}
\def\textpagefraction{.001}

\shorttitle{Optimal boundary control of coupled PDE--SDE systems}
\shortauthors{Y.-I. Gamrani, J. Auriol}

\title [mode = title]{Optimal Boundary Control for Coupled PDE-SDE Systems in a Stochastic Framework}

\author[1,2]{Yun-Ithry Gamrani}
\cormark[1]
\ead{charles-joseph.gamrani@polytechnique.edu}
\credit{Conceptualization, Methodology, Formal analysis, Software, Investigation, Visualization, Writing -- original draft}
\affiliation[1]{organization={Centre de Math\'ematiques Appliqu\'ees (CMAP), UMR CNRS 7641, \'Ecole polytechnique, Institut Polytechnique de Paris},
            city={Palaiseau},
            country={France}}
\affiliation[2]{organization={Siggmund},
            city={Paris},
            country={France}}

\author[3]{Jean Auriol}
\ead{jean.auriol@centralesupelec.fr}
\credit{Conceptualization, Methodology, Validation, Supervision, Writing -- review \& editing}
\affiliation[3]{organization={Laboratoire des Signaux et Syst\`emes (L2S), UMR CNRS 8506, CentraleSup\'elec, Universit\'e Paris-Saclay},
            city={Gif-sur-Yvette},
            country={France}}

\cortext[1]{Corresponding author}

\begin{abstract}
This work considers the optimal boundary control of a coupled system made of a finite-dimensional stochastic state and a spatially distributed state governed by a parabolic equation. With an applied perspective, it extends previous work on linear-quadratic interconnections of stochastic differential equations and parabolic equations to nonlinear dynamics and criteria. Following the framework of stochastic optimal control in infinite dimension, we write the coupled dynamics as a stochastic evolution equation on a product Hilbert space, show that its cascade structure ensures well-posedness, and write the associated Hamilton-Jacobi-Bellman equation. We then propose a numerical method based on a lifting of the boundary input, a spectral reduction of the distributed state, and Howard's policy iteration with neural networks. We bound the errors due to the spectral truncation and to the approximation of the lifting operator, and show that the penalization of the control does not change the value in the limit. The method is illustrated on a linear-quadratic benchmark with an explicit solution and with a non linear dynamics on the unit disk. The resulting feedback improves by about $10\%$ on a tracking LQ feedback and by $12$ to $15\%$ on the best open-loop control.
\end{abstract}

\begin{highlights}
\item Extends linear-quadratic SDE-PDE interconnections to nonlinear stochastic control
\item Cascade structure ensures well-posedness and yields an infinite-dimensional HJB
\item Lifting and spectral reduction yield a tractable finite-dimensional HJB equation
\item Error bounds for spectral truncation and lifting approximation
\item Policy iteration with neural networks steers a bistable state through heat
\end{highlights}

\maketitle

\section{Introduction}\label{intro}

Many dynamical systems combine a spatially distributed process with a few lumped variables: a temperature, a concentration or a density evolves over a physical domain, while the quantity of interest is described by a finite-dimensional stochastic process \citep{masiero2010stochastic,chemetov2024boundary}. Actuation is often only available at the boundary of the distributed subsystem, while the lumped state depends on a boundary observation of the distributed state. The resulting interconnection is infinite-dimensional, boundary controlled and subject to uncertainty.

In this paper, we consider a parabolic state $\rho_t$ defined on a bounded domain $\Omega\subset\R^p$, coupled to a stochastic state $X_t\in\R^n$. Let $(\Omega_{\mathbb{P}},\mathcal{F},\mathbb{P})$ be a probability space, where the subscript distinguishes the sample space from the spatial domain $\Omega$, $(\mathcal{F}_t)_{t\in [0,T]}$ a filtration and $(W_t)_{t\in[0,T]}$ a standard $d$-dimensional $(\mathcal{F}_t)_{t\in [0,T]}$-Brownian motion. At an informal level, the class of systems under consideration can be written as
\begin{equation}
\label{eq:intro-system}
\left\{
\begin{aligned}
    \partial_t \rho_t &= A\rho_t && \text{in }\Omega,\\
    \mathcal{B}\rho_t &= u_t && \text{on }\partial\Omega,\\
    \mathrm{d}X_t &= a\bigl(t,X_t,C\rho_t\bigr)\,\mathrm{d}t
    + \sigma\bigl(t,X_t,C\rho_t\bigr)\,\mathrm{d}W_t,
\end{aligned}
\right.
\end{equation}
where $A$ is a differential operator with dense domain $D(A) \subset \Ltwo(\Omega)$, $\mathcal{B}$ is a boundary operator, $C$ denotes the observation through which the PDE affects the finite-dimensional component, and $u$ is the boundary control. The coefficients $a$ and $\sigma$ are measurable functions satisfying the assumptions given in Section~\ref{sec:general}, which ensure the existence and uniqueness of a solution to the system. Given a running reward $f$ and a terminal reward $g$, the objective is to maximize
\begin{equation}
\label{eq:intro-cost}
    \begin{aligned}
    J(t,x,\rho;u)
    =\E\Bigl[&
        \int_t^T f\bigl(s,X_s,u_s\bigr)\,\mathrm{d}s
        +g(X_T) \\
        &\Big|\; X_t=x,\ \rho_t=\rho
    \Bigr]
    \end{aligned}
\end{equation}
over an admissible class of progressively measurable controls. Although the stochastic forcing in \eqref{eq:intro-system} acts only on the lumped component, the relevant Markov state is the pair $(X_t,\rho_t)$ and therefore belongs to the product space $\R^n\times\mathcal{H}$, where $\mathcal{H}$ is the natural state space of the PDE.

Three difficulties arise. Boundary actuation is represented by an unbounded operator; dynamic programming leads to a degenerate Hamilton--Jacobi--Bellman (HJB) equation on an infinite-dimensional space, for which classical solutions cannot be expected; and any implementable feedback requires a finite-dimensional approximation that remains consistent with the boundary coupling.

\paragraph{Previous works.} Stochastic control of finite-dimensional systems relies on HJB equations and viscosity solutions \citep{yong1999,fleming2006controlled,crandall1992usersguideviscositysolutions}. This approach is extended to infinite dimension in \citet{fabbri_stochastic_2017}, which covers the boundary control of parabolic equations. Interconnections of stochastic differential equations and PDEs have been studied in the linear-quadratic case through Riccati equations \citep{velho2024stabilizationoptimalcontrolinterconnected,velho2025}, by backstepping for hyperbolic systems \citep{auriol:hal-04051077,zhang:hal-04621487}, see \citet{vazquez:hal-05037115} for a survey, and by modal decomposition with Neumann actuation \citep{WANG2022109}. Numerically, the HJB equation of reduced models of parabolic equations has been solved after proper orthogonal decomposition \citep{kunisch2004hjb}, by successive Galerkin approximations, which are a form of policy iteration \citep{BEARD19972159,kalise2018polynomial}, by tensor decompositions \citep{dolgov2021tensor}, and by Galerkin approximations in Hilbert spaces \citep{chekroun2017galerkinapproximationsnonlinearoptimal}; these works consider deterministic problems. Neural networks offer an alternative in higher dimension, through physics-informed residual minimization \citep{RAISSI2019686}, backward stochastic methods \citep{BachouchHureLangrene2022}, policy iteration \citep{Howard1960,dupret2026deep} and reinforcement learning, including in infinite dimension \citep{zhang2025}.

\paragraph{Contribution.} This paper is application-oriented: it formalizes a dynamic-programming framework that extends the linear-quadratic setting of \citet{velho2024stabilizationoptimalcontrolinterconnected,velho2025} to nonlinear dynamics and criteria, and provides a numerical method with error bounds. We do not aim at new well-posedness or uniqueness results for infinite-dimensional HJB equations: we rely on \citet{fabbri_stochastic_2017} for the dynamic programming principle and the viscosity characterization, and leave the uniqueness of the viscosity solution in our setting open (Section~\ref{sec:general}). More precisely:
\begin{itemize}
    \item we cast the coupled dynamics into the framework of \citet[Section~2.6.2]{fabbri_stochastic_2017}, as an evolution equation on the product space $\R^n\times\mathcal{H}$, show that the cascade structure of the system yields well-posedness despite the boundary observation and the degenerate noise, and write the associated HJB equation;
    \item we move the boundary input inside the domain through a variational lifting, reduce the distributed state spectrally, and bound the resulting errors on the criterion and on the value function, for rewards with quadratic or exponential growth, as well as the effect of the penalization of the control;
    \item we solve the reduced HJB equation by policy iteration with neural networks, and validate the method on a linear-quadratic benchmark with an explicit solution and on a nonlinear problem on the unit disk, in which the heat flux must switch a bistable state between its two wells following a seasonal target, under an exponential utility and a seasonal multiplicative noise.
\end{itemize}

\paragraph{Organization.} Section~\ref{sec:lq} treats the linear-quadratic benchmark, Section~\ref{sec:general} sets the general framework, Section~\ref{sec:variational} presents the variational lifting, the error bounds and the experiment on the disk, and Section~\ref{sec:conclusion} concludes.

\section{A linear-quadratic model}
\label{sec:lq}
This section is a motivating example: a linear-quadratic problem with an explicit solution, which introduces the main ideas (lifting, penalization, spectral truncation, policy iteration) in the simplest setting and serves as a sanity check for the numerical method.

\subsection{Formulation of the model}

We consider a version of system \eqref{eq:intro-system} with linear dynamics and a quadratic cost, similar to the one treated in \citet{velho2025}. Let $(W_t)_{t\in[0,T]}$ be a standard one-dimensional Brownian motion adapted to a filtration $(\mathcal{F}_t)_{t\in[0,T]}$. In this section, $\xi\in(0,1)$ denotes the space variable, so as to keep $x$ for the value of the scalar state, and $\rho_0\in H^1(0,1)$. We denote by $\mathcal{U}_t$ the set of $\R^2$-valued, $(\mathcal{F}_s)$-progressively measurable processes $u=(u^1_s,u^2_s)_{s\in[t,T]}$ such that $\E\int_t^T|u_s|^2\,\mathrm{d}s<+\infty$, $\mathcal{U}:=\mathcal{U}_0$, and consider
\begin{equation}
\label{lqg:pb}
\left\{\begin{aligned}
& \sup_{u \in \mathcal{U}} \ \E\Bigl[\int_0^T\bigl(X_t - \tfrac{1}{2}|u_t|^2\bigr)\mathrm{d}t \Bigr] \quad \text{s.t.}\\
& \mathrm{d}X_t = \bigl(a_0(\mu - X_t) + \kappa - \rho(t,0) + \omega - \rho(t,1)\bigr)\mathrm{d}t \\
& \qquad\quad + \sigma (\mu-X_t)\, \mathrm{d}W_t, \qquad X_0=x_0,\\
& \partial_t\rho(t,\xi) = \partial_{\xi\xi} \rho(t,\xi), \qquad \xi\in(0,1),\\
& \partial_\xi\rho(t,0) = u^1_t, \quad \partial_\xi\rho(t,1) = u^2_t, \quad \rho(0,\cdot) = \rho_0 .
\end{aligned} \right.
\end{equation}

\paragraph{Lifting.} Since the control acts at the boundary, the Hamilton-Jacobi-Bellman equation of \eqref{lqg:pb} involves an unbounded operator (see Section~\ref{sec:general}). We therefore move the control inside the domain. For $\lambda>0$, let $\psi^1,\psi^2$ solve $\psi''=\lambda\psi$ on $(0,1)$ with $\psi^{1\,\prime}(0)=1$, $\psi^{1\,\prime}(1)=0$, $\psi^{2\,\prime}(0)=0$, $\psi^{2\,\prime}(1)=1$, \textit{i.e.}
\[
\psi^1(\xi) = -\frac{\cosh\bigl(\sqrt{\lambda}(1-\xi)\bigr)}{\sqrt{\lambda}\sinh(\sqrt{\lambda})},\qquad
\psi^2(\xi) = \frac{\cosh(\sqrt{\lambda}\,\xi)}{\sqrt{\lambda}\sinh(\sqrt{\lambda})}.
\]
We restrict ourselves to controls of the form $\mathrm{d}u^i_t = (\lambda u^i_t + w^i_t)\,\mathrm{d}t$, $u^i_0=0$, $i=1,2$, where $w=(w^1,w^2)$ is the new control. Then $z := \rho - \psi^1u^1 - \psi^2u^2$ satisfies homogeneous Neumann boundary conditions and
\[
\partial_t z = \partial_{\xi\xi} z - \psi^1 w^1_t - \psi^2 w^2_t, \qquad z(0,\cdot)=\rho_0 .
\]
This restriction amounts to considering controls with zero initial value and square-integrable time derivative, with $w=\dot u-\lambda u$; such controls are dense in $\mathcal{U}$ for the norm of $L^2(\Omega_{\mathbb{P}}\times[0,T])$. Unlike \citet{velho2025}, the initial value of the control is not optimized. Since $\psi^1(0)+\psi^1(1) = -c_\lambda$ and $\psi^2(0)+\psi^2(1) = c_\lambda$, with $c_\lambda := \coth(\sqrt\lambda/2)/\sqrt\lambda$, the drift of $X$ reads $b_x(X_t,z_t,u_t)$, where
\[
b_x(x,z,u) := a_0(\mu-x) + \kappa+\omega - z(0) - z(1) + c_\lambda(u^1-u^2).
\]
The state $Y = (X, z, u^1, u^2)$ thus solves
\begin{equation}
    \label{lq:dyn}
  \mathrm{d}Y_t = \bigl(\tilde{A}Y_t + b(Y_t, w_t)\bigr)\mathrm{d}t + \tilde{\sigma}(Y_t)\,\mathrm{d}\tilde{W}_t,
\end{equation}
where $\tilde{A} = \operatorname{diag}(0,\partial_{\xi\xi},0,0)$, with homogeneous Neumann boundary conditions, $b = \bigl(b_x,\,-\psi^1w^1 - \psi^2w^2,\,\lambda u^1 + w^1,\,\lambda u^2 + w^2\bigr)$, $\tilde{\sigma}(x,z,u) = \operatorname{diag}\bigl(\sigma(\mu - x),0,0,0\bigr)$, and $\tilde{W}$ is a $Q$-Wiener process with $Q = \operatorname{Id}_\R \oplus 0$. Equation \eqref{lq:dyn} is a particular case of the equations of Section~\ref{sec:general}; the traces $z(0)$ and $z(1)$ are well defined along the trajectories, since $z_t\in H^1(0,1)$.

\paragraph{Penalization and HJB equation.} Since $w$ enters the dynamics linearly, the Hamiltonian has no maximizer in general. We therefore penalize the new control and maximize
\[
\mathcal{J}_\delta(w) = \E\Bigl[\int_0^T \bigl(X_t - \tfrac{1}{2}|u_t|^2 - \tfrac{\delta}{2}|w_t|^2\bigr)\mathrm{d}t\Bigr],
\]
where $\delta>0$ is a small parameter, over the set $\mathcal{W}$ of $\R^2$-valued progressively measurable processes such that $\E\int_0^T|w_t|^2\,\mathrm{d}t<+\infty$. The associated value function $V_\delta(t,x,z,u)$ solves the Hamilton-Jacobi-Bellman equation (see Proposition~\ref{prop:lq-explicit} below)
\begin{equation}
\label{lqg:hjb}
\left\{\begin{aligned}
&\partial_tv + \langle \partial_{\xi\xi} z, D_zv\rangle + b_x\,\partial_x v + \lambda\bigl(u^1\partial_{u^1}v + u^2\partial_{u^2}v\bigr) \\
&\quad + \tfrac{1}{2}\sigma^2(\mu-x)^2\partial_{xx}v + x - \tfrac{1}{2}|u|^2 \\
&\quad + \sup_{w\in\R^2}\Bigl( \sum_{i=1}^2 w^i\bigl(\partial_{u^i}v - \langle \psi^i,D_z v\rangle\bigr) - \tfrac{\delta}{2}|w|^2\Bigr) = 0, \\
&v(T,x,z,u) = 0 ,
\end{aligned}\right.
\end{equation}
where the supremum is attained at $w^{i,*} = \bigl(\partial_{u^i}v - \langle \psi^i, D_z v \rangle\bigr)/\delta$, which provides the optimal feedback.

\paragraph{Spectral form.} The functions $e_0 \equiv 1$ and $e_k(\xi) = \sqrt{2}\cos(k\pi \xi)$, $k\geq1$, form a Hilbert basis of eigenfunctions of the Neumann Laplacian, with eigenvalues $-k^2\pi^2$. Writing $z = \sum_k z_k e_k$, we have $\langle \partial_{\xi\xi}z, D_zv\rangle = -\sum_k k^2\pi^2 z_k\,\partial_{z_k}v$, $z(0)+z(1) = 2z_0 + 2\sqrt{2}\sum_{k\geq1}z_{2k}$ and $\langle\psi^i,D_zv\rangle = \sum_k \psi^i_k\,\partial_{z_k}v$, where, by two integrations by parts, $\psi^1_k = -e_k(0)/(\lambda + k^2\pi^2)$ and $\psi^2_k = e_k(1)/(\lambda + k^2\pi^2)$. With the supremum computed explicitly, equation \eqref{lqg:hjb} becomes
\begin{equation}
\label{HJBLQGspec}
\left\{\begin{aligned}
&\partial_tv - \sum_{k \in \mathbb{N}}k^2\pi^2 z_k \partial_{z_k}v + b_x\,\partial_x v + \lambda\bigl(u^1\partial_{u^1}v + u^2\partial_{u^2}v\bigr) \\
&\quad + \tfrac{1}{2}\sigma^2(\mu-x)^2\partial_{xx}v + x - \tfrac{1}{2}|u|^2 \\
&\quad + \frac{1}{2\delta}\sum_{i=1}^{2}\Bigl(\partial_{u^i}v - \sum_{k \in \mathbb{N}}\psi^i_k\,\partial_{z_k}v\Bigr)^2 = 0, \\
&v(T,x,z,u) = 0 .
\end{aligned}\right.
\end{equation}
For $N \in \mathbb{N}^*$, we consider the truncated equation obtained by keeping only the modes $0\leq k\leq N-1$, whose state $(x,z_0,\dots,z_{N-1},u^1,u^2)$ has dimension $N+3$. In the present linear-quadratic case, both \eqref{HJBLQGspec} and its truncation can be solved explicitly, which provides an exact reference for the numerical methods.

\begin{proposition}[Explicit solution]
\label{prop:lq-explicit}
Let $p$, $q_x$, $q_k$ ($k\in\mathbb{N}$), $q_{u^1}$, $q_{u^2}$ and $r$ be the solutions on $[0,T]$, with zero terminal condition at $t=T$, of
\[
\left\{\begin{aligned}
& p' + 2\lambda p + 1 - p^2/\delta = 0, \qquad q_x' - a_0\,q_x + 1 = 0, \\
& q_k' - k^2\pi^2 q_k - \bigl(e_k(0)+e_k(1)\bigr)q_x = 0, \qquad k\in\mathbb{N},\\
& q_{u^i}' + \lambda q_{u^i} + s_i\, c_\lambda\, q_x - p\,\theta^i/\delta = 0, \quad i=1,2,\\
& r' + (a_0\mu+\kappa+\omega)\,q_x + \tfrac{1}{2\delta}\textstyle\sum_{i=1}^2 (\theta^i)^2 = 0,
\end{aligned}\right.
\]
where $\theta^i := q_{u^i} - \sum_{k}\psi^i_k\, q_k$, $s_1 = 1$ and $s_2=-1$. Then
\begin{equation}
\label{lq:explicit}
\begin{aligned}
v(t,x,z,u) ={}& -\tfrac{p(t)}{2}|u|^2 + q_x(t)\,x + \textstyle\sum_{k} q_k(t)\,z_k \\
& + q_{u^1}(t)\,u^1 + q_{u^2}(t)\,u^2 + r(t)
\end{aligned}
\end{equation}
is the value function $V_\delta$, and the optimal feedback is
\begin{equation}
\label{lq:explicit-control}
w^{i,*}(t,u^1,u^2) = \bigl(\theta^i(t) - p(t)\,u^i\bigr)/\delta, \qquad i=1,2 .
\end{equation}
The same formulas, with the sums restricted to $0\leq k\leq N-1$, solve the truncated equation.
\end{proposition}

\begin{proof}
For $v$ given by \eqref{lq:explicit}, $\partial_{xx}v = 0$, $\partial_x v = q_x$, $\partial_{z_k}v = q_k$ and $\partial_{u^i}v - \sum_k\psi^i_k\,\partial_{z_k}v = \theta^i - p\,u^i$. Plugging these expressions into \eqref{HJBLQGspec} gives a polynomial of degree two in $(x,z,u)$, whose coefficients are, up to constant factors, the left-hand sides of the above equations, and therefore vanish. Since $v$ is quadratic and the feedback \eqref{lq:explicit-control} is affine, a standard verification argument shows that $v=V_\delta$ and that $w^*$ is optimal. The Riccati equation is solved in closed form, with roots $p_\pm := \delta\bigl(\lambda\pm\sqrt{\lambda^2+1/\delta}\bigr)$, and the other equations by variation of constants.
\end{proof}

\begin{remark}
\label{rem:lq-benchmark}
The optimal feedback \eqref{lq:explicit-control} depends neither on $x$ nor on $z$, nor on $\sigma$, $\mu$, $\kappa$, $\omega$: since the reward is linear in $X$ and the dynamics is affine, only the deterministic expectation of $X$ matters. This example thus does not illustrate the role of the noise, but it provides an exact solution against which numerical value functions and controls can be compared. Moreover, $q_k=0$ for odd $k$ and $\psi^i_k\,q_k = O(k^{-4})$, so that the truncation error on $\theta^i$ is of order $N^{-3}$.
\end{remark}

\subsection{Algorithm description}

Even in finite dimension, solving the HJB equation is difficult: finite-difference schemes suffer from the curse of dimensionality, and viscosity solutions may have gradient discontinuities \citep{crandall1992usersguideviscositysolutions}. We use neural networks, which adapt better to higher dimensions, within Howard's policy iteration \citep{Howard1960}: the value function and the policy are learned alternately, as described in Algorithm~\ref{PI}.

In Algorithm~\ref{PI}, $y$ denotes the reduced state $(x,z_0,\dots,z_{N-1},u^1,u^2)$, and $\mathbb{H}(t,y,p,S;w)$ denotes the Hamiltonian evaluated at the control $w\in\R^2$, \textit{i.e.} the left-hand side of the truncated version of \eqref{lqg:hjb} without $\partial_t v$, where $Dv$ and $D^2v$ are replaced by $p$ and $S$ and the supremum is replaced by its argument evaluated at $w$. The value function and the policy are parametrized by neural networks. The terminal condition $v(T,\cdot)=0$ is imposed exactly through the ansatz
\[
v_\theta(t,y) = (T-t)\,\mathrm{NN}_\theta(t,y),
\]
so that each policy evaluation solves the linear equation associated with the current policy together with its terminal condition, as in Howard's algorithm. The policy is a second network $w_\vartheta$. The training points are the states visited by the current policy. Indeed, the HJB equation is of transport type in the directions $(z,u)$: the value at a point is determined by the trajectory starting from it, and sampling along trajectories avoids leaving the value function undetermined in the regions actually reached by the policy \citep{kim2025physics}.

\begin{algorithm*}[t]
    \caption{Policy iteration algorithm}
    \label{PI}
        \begin{algorithmic}[1]
        \Require Number of iterations $K$, numbers of gradient steps $m_v$ for $v$ and $m_w$ for $w$, initial networks $\mathrm{NN}_{\theta_0}$, $w_{\vartheta_0}$, number of simulated trajectories $M$, exploration level $\varepsilon_w>0$.
        \For{$\ell=0,\dots,K-1$}
            \State \textbf{Data:} simulate $M$ trajectories of the truncated system under the policy $w_{\vartheta_\ell}$ perturbed by a Gaussian noise of standard deviation $\varepsilon_w$, and collect the visited points $\mathcal{D}_\ell=\{(t_i,y_i)\}$.
            \State \textbf{Policy evaluation:} perform $m_v$ gradient descent steps to compute
            \[
            \theta_{\ell+1} \in \operatorname*{arg\,min}_{\theta} \frac{1}{|\mathcal{D}_\ell|}\sum_{(t_i,y_i)\in\mathcal{D}_\ell} \bigl|\partial_tv_\theta(t_i,y_i) + \mathbb{H}\bigl(t_i,y_i,Dv_\theta,D^2v_\theta; w_{\vartheta_\ell}(t_i,y_i)\bigr) \bigr|^2, \qquad v_\theta = (T-t)\,\mathrm{NN}_\theta .
            \]
            \State \textbf{Policy improvement:} perform $m_w$ gradient ascent steps to compute
            \[
            \vartheta_{\ell+1} \in \operatorname*{arg\,max}_{\vartheta} \frac{1}{|\mathcal{D}_\ell|}\sum_{(t_i,y_i)\in\mathcal{D}_\ell} \mathbb{H}\bigl(t_i,y_i,Dv_{\theta_{\ell+1}},D^2v_{\theta_{\ell+1}}; w_\vartheta(t_i,y_i)\bigr).
            \]
        \EndFor
        \State \Return $v_{\theta_K}$, $w_{\vartheta_K}$.
    \end{algorithmic}
    \end{algorithm*}

\begin{remark}[Exact policy iteration, LQ case]
\label{rem:kleinman}
In the setting of Proposition~\ref{prop:lq-explicit}, consider the exact policy iteration, in which each policy evaluation is solved exactly. If the policy is of the form $w^n(t,u)=a^n(t)-k^n(t)\,u$, as is the case for $w^0=0$, its value function has the form \eqref{lq:explicit}, where $p$ is replaced by the solution $p^n$ of the linear equation
\[
(p^n)' + 2\bigl(\lambda-k^n\bigr)p^n + 1 + \delta\,(k^n)^2 = 0, \quad p^n(T) = 0,
\]
and the improvement step \eqref{lq:explicit-control} gives a policy of the same form, with $k^{n+1}=p^n/\delta$. The iteration $p^n\mapsto p^{n+1}$ is thus the Newton-Kleinman iteration for the Riccati equation of Proposition~\ref{prop:lq-explicit} \citep{kleinman1968iterative}, here in its finite-horizon form. With the parameters of Section~\ref{subsec:lq-num} and $w^0=0$, $p^n$ decreases monotonically to $p$ and the convergence is quadratic: $\sup_{t}|p^n(t)-p(t)|$ equals $4\cdot10^{-1}$, $2\cdot10^{-3}$ and $3\cdot10^{-12}$ for $n=2,4,6$. The benchmark therefore tests the neural approximation of a scheme whose exact version converges.
\end{remark}

\subsection{Numerical application}
\label{subsec:lq-num}

We solve the truncated HJB equation with two methods: the policy iteration Algorithm~\ref{PI}, and a physics-informed neural network (PINN) inspired by \citet{RAISSI2019686}, which directly minimizes the residual of \eqref{HJBLQGspec}, truncated, where the supremum is computed explicitly. Both methods use the ansatz $v_\theta=(T-t)\,\mathrm{NN}_\theta$, networks with three hidden layers of $64$ neurons and $\tanh$ activation, the same total number of gradient steps, and training points drawn along trajectories of the current (or greedy) policy. The parameters are $\lambda = 1$, $\kappa = 0.5$, $\omega = -0.6$, $\delta = 0.1$, $a_0 = 1$, $\mu = 2$, $\sigma = 0.1$, $x_0 = 1$, $T = 1$, $\rho_0 = 0$ and $N = 5$, and the training parameters are those of Table~\ref{tab:disk-params}. The errors are computed with respect to the explicit solution of Proposition~\ref{prop:lq-explicit}, on states visited by the optimal policy, and the closed-loop criteria $\mathcal{J}_\delta$, penalization included, are estimated with $10\,000$ Monte Carlo trajectories.

\begin{figure*}[t]
    \centering
    \includegraphics[width = 0.8\textwidth]{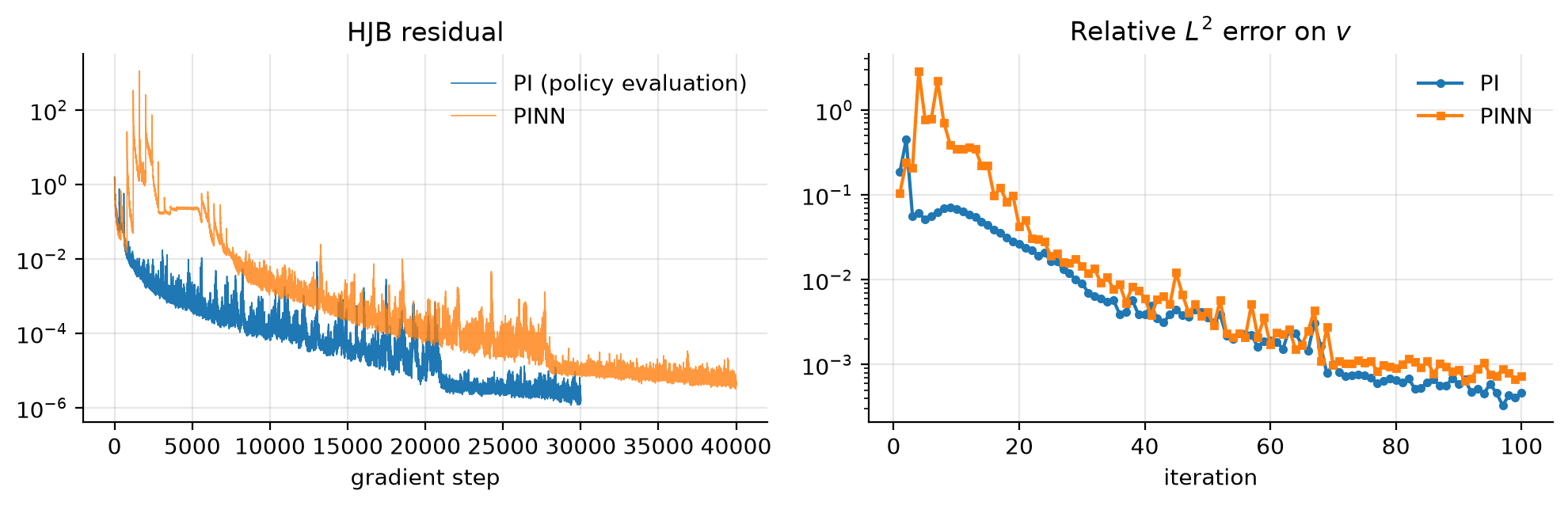}\\
    \includegraphics[width = 0.8\textwidth]{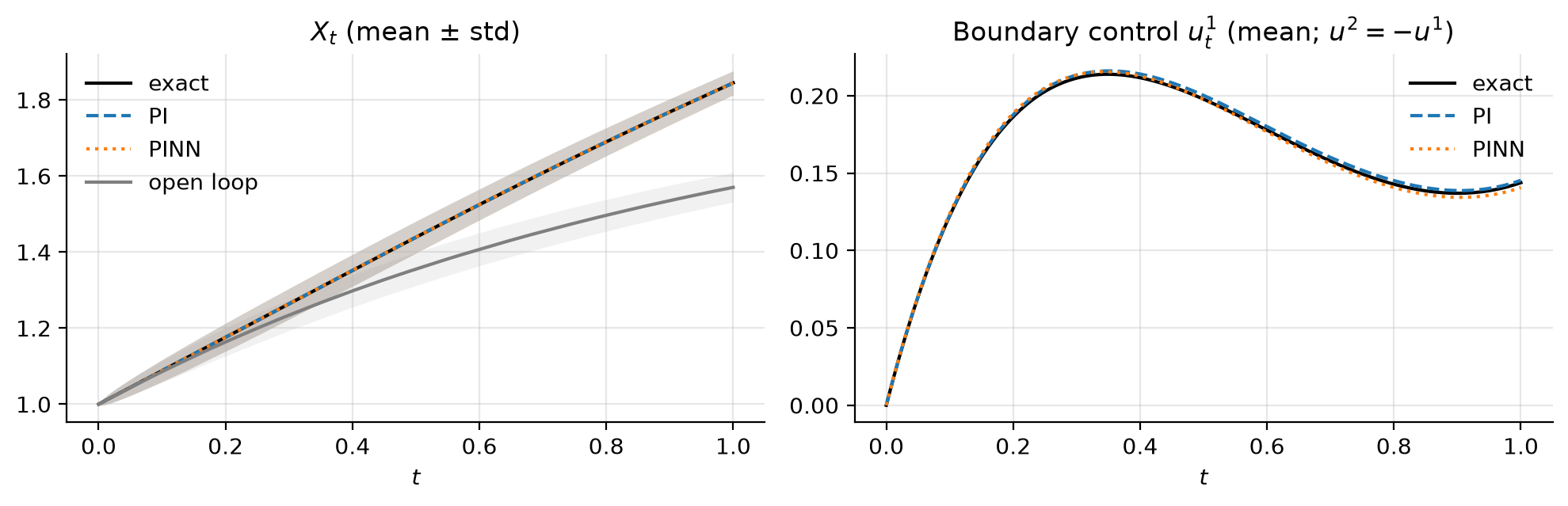}
    \caption{Linear-quadratic benchmark. Top: HJB residual during training (left) and relative $L^2$ error on the value function after each iteration (right). Bottom: mean and standard deviation of $X_t$ (left) and mean boundary control $u^1_t$ (right), for the exact feedback, policy iteration, the PINN and the open loop.}
    \label{fig:lq}
\end{figure*}

Both methods converge (Figure~\ref{fig:lq}, top): after $100$ iterations, the relative $L^2$ error on the value function is $4.7\cdot10^{-4}$ for policy iteration and $7.3\cdot10^{-4}$ for the PINN, and the relative error on the feedback is $2.3\%$ and $3.0\%$, respectively (Table~\ref{tab:lq}). The error on the feedback is larger, since $w^*$ involves the gradient of $v$ divided by $\delta$. In closed loop, both feedbacks are indistinguishable from the optimal one: the controlled trajectories and boundary controls coincide with the exact ones (Figure~\ref{fig:lq}, bottom), and the Monte Carlo estimates of the criterion agree within their confidence intervals. The control increases the criterion by about $3.8\%$ with respect to the open loop. Policy iteration is slightly more accurate than the PINN for the same computational budget, and its exact counterpart converges in a few iterations (Remark~\ref{rem:kleinman}); the larger number of iterations needed here comes from the approximate resolution of each policy evaluation.

\begin{table}[htbp]
    \centering
    \caption{Linear-quadratic benchmark: value at the initial state, relative errors on $v$ and $w$, and closed-loop criterion ($10\,000$ trajectories, $95\%$ confidence intervals). The criterion is the penalized criterion $\mathcal{J}_\delta$, which includes the term $-\frac{\delta}{2}|w_t|^2$, so that it can be compared with $v(0,y_0)=V_\delta$; for the open loop $u=0$, $w=0$ and the penalization vanishes.}
    \label{tab:lq}
    \begin{tabular}{lcccc}
        \hline
        & $v(0,y_0)$ & err.\ $v$ & err.\ $w$ & criterion \\
        \hline
        Exact & $1.3818$ & -- & -- & $1.3819\pm0.0006$ \\
        PI & $1.3812$ & $0.05\%$ & $2.3\%$ & $1.3818\pm0.0006$ \\
        PINN & $1.3817$ & $0.07\%$ & $3.0\%$ & $1.3818\pm0.0006$ \\
        Open loop & -- & -- & -- & $1.3316\pm0.0006$ \\
        \hline
    \end{tabular}
\end{table}

This first example shows that, once the boundary control has been moved inside the domain, a spectral truncation makes the problem accessible to standard algorithms. It relies however on two features specific to the one-dimensional heat equation: the lifting functions $\psi^1,\psi^2$ and the eigenbasis of the Laplacian are explicit. Section~\ref{sec:general} sets the general framework, and Section~\ref{sec:variational} replaces the explicit lifting by a variational one.

\section{Well-posedness and dynamic programming in the general case}
\label{sec:general}
We now turn to the general class of systems \eqref{eq:intro-system}--\eqref{eq:intro-cost}. This section does not contain new well-posedness or uniqueness results: it casts the coupled system into the framework of \citet{fabbri_stochastic_2017}, where the boundary control of the heat equation is treated in Section~2.6.2, and identifies the assumptions under which the results of this framework apply.

\subsection{Setting and well-posedness}
\label{subsec:spde}
\label{subsec:class}
Let $\Omega\subset\R^p$ be a bounded domain with a boundary of class $\mathcal{C}^\infty$, and $A=\sum_{|m|\leq 2}a_m(\xi)D^m$ a second-order operator ($k_A=2$) with continuous coefficients, uniformly elliptic in the sense that $-\sum_{|m|=2}a_m(\xi)\zeta^m\geq c_0|\zeta|^2$ for some $c_0>0$ and all $\xi\in\Omega$, $\zeta\in\R^p$. We denote by $\gamma_0$ the trace operator, by $\partial_\nu$ the outward normal derivative, by $A_N$ the realization of $A$ with homogeneous Neumann boundary conditions, assumed self-adjoint with compact resolvent, and $A_N^\lambda := A_N - \lambda I$, with $\lambda$ large enough so that $-A_N^\lambda$ is positive. The Neumann operator $N_\lambda$ maps a boundary datum $\gamma$ to the solution $\rho$ of $A\rho=\lambda\rho$ in $\Omega$, $\partial_\nu\rho=\gamma$ on $\partial\Omega$; by \citet[Theorem~C.5 and Proposition~C.8]{fabbri_stochastic_2017}, $N_\lambda\in\mathcal{L}\bigl(H^s(\partial\Omega),H^{s+3/2}(\Omega)\bigr)$ for $s\geq0$, and $N_\lambda\in\mathcal{L}\bigl(\Ltwo(\partial\Omega),\mathcal{D}((-A_N^\lambda)^{3/4-\epsilon})\bigr)$ for every $\epsilon>0$. We consider a Neumann boundary control and a trace observation:
\begin{equation}
    \label{Pb5}
\left\{ \begin{aligned}
& \sup_{u} \ \E\Bigl[\int_0^T f(t,X_t,u_t)\,\mathrm{d}t + g(X_T)\Bigr] \quad \text{s.t.}\\
& \partial_t\rho_t = A\rho_t \ \text{ in } \Omega, \quad \partial_\nu \rho_t = u_t \ \text{ on } \partial\Omega,\\
& \mathrm{d}X_t = a(t,X_t, \gamma_0\rho_t)\,\mathrm{d}t + \sigma(t,X_t, \gamma_0\rho_t)\,\mathrm{d}W_t, \\
& X_0 = x_0, \quad \rho_0 \text{ given},
\end{aligned}\right.
\end{equation}
where the supremum is taken over the set $\mathcal{U}$ of progressively measurable processes $u$ with values in a set $\Lambda\subset\Ltwo(\partial\Omega)$ and such that $\E\int_0^T\|u_t\|^2\mathrm{d}t<+\infty$. Since $\rho_t - N_\lambda u_t$ satisfies homogeneous Neumann boundary conditions, the state equation can be written \citep{lasiecka2000control}
\[
\dot{\rho}_t = A_N\rho_t + (-A_N^\lambda)^\beta B_\lambda u_t, \qquad B_\lambda := (-A_N^\lambda)^{1-\beta}N_\lambda ,
\]
where $B_\lambda$ is bounded from $\Ltwo(\partial\Omega)$ to $\Ltwo(\Omega)$ for $\beta \in \left]\frac{1}{4}, \frac{1}{2}\right[$, as in the Neumann boundary control problem of \citet[Section~2.6.2]{fabbri_stochastic_2017}. Similarly, the trace can be written $\gamma_0\rho = C_\lambda(-A^\lambda_N)^\gamma\rho$, where $C_\lambda := \gamma_0(-A^\lambda_N)^{-\gamma}$ is bounded from $\Ltwo(\Omega)$ to $\Ltwo(\partial\Omega)$ for $\gamma>1/4$, since $\mathcal{D}((-A_N^\lambda)^{\theta})=H^{2\theta}(\Omega)$ for $0<\theta<3/4$ \citep[Appendix~C, (C.11)]{fabbri_stochastic_2017}. With $Y_t=(X_t,\rho_t)$, the dynamics of \eqref{Pb5} is a stochastic evolution equation on the product Hilbert space $\tilde{\mathcal{H}}:=\R^n\times\Ltwo(\Omega)$,
\begin{equation}
\label{Pb6}
\begin{aligned}
\mathrm{d}Y_t = {}& \bigl(\tilde{A}_N Y_t + \tilde{a}(t,Y_t,u_t)\bigr)\mathrm{d}t \\
& + \tilde{\sigma}(t,Y_t)\,\mathrm{d}W_t,
\end{aligned}
\end{equation}
with
\[
\begin{aligned}
&\tilde{A}_N := \operatorname{diag}(0,A_N), \quad \tilde{\sigma}(t,(x,\rho)) := \bigl(\sigma(t,x,\gamma_0\rho),\,0\bigr),\\
&\tilde{a}(t,(x,\rho),u) := \bigl(a(t,x,\gamma_0\rho),\,(-A_N^\lambda)^\beta B_\lambda u\bigr);
\end{aligned}
\] the noise $(W_t,0)$ is a $Q$-Wiener process with finite-rank covariance, in the sense of \citet{daprato2014} and \citet[Chapter~1]{fabbri_stochastic_2017}. The control operator is unbounded and the observation is not continuous on $\Ltwo(\Omega)$, so that the general results for Lipschitz coefficients do not apply directly. We use instead the cascade structure of the system: $\rho$ does not depend on $X$.

\begin{hypothesis}
\label{hyp:lip-trace}
There exists $C>0$ such that, for all $t\in[0,T]$, $x,x_1,x_2\in\R^n$ and $y,y_1,y_2\in\Ltwo(\partial\Omega)$ (in $\R^q$ in Section~\ref{sec:variational}, where the observation is finite-dimensional), $\|a(t,x_1,y_1) - a(t,x_2,y_2) \| + \|\sigma(t,x_1,y_1) - \sigma(t,x_2,y_2) \| \leq C(\|x_1 - x_2\| + \|y_1 - y_2\|)$ and $\|a(t,x,y)\| + \|\sigma(t,x,y)\| \leq C( 1+ \|x\| + \|y\|)$.
\end{hypothesis}

The rewards are allowed to grow quadratically, which covers tracking criteria such as $-(x-x_{\mathrm{ref}})^2$ and quadratic costs in the control, or exponentially in the state, which covers exponential utilities $-\frac1\eta e^{-\eta\langle c,x\rangle}$ (constant absolute risk aversion, CARA). For $\theta_f\geq0$, we denote by
\[
\phi_{\theta_f}(x) := (1+\|x\|)\,e^{\theta_f\|x\|}, \qquad x\in\R^n,
\]
the growth weight of the rewards.

\begin{hypothesis}
\label{hyp:reward}
The functions $f$ and $g$ are measurable, and there exist $L_f>0$ and $\theta_f\geq0$ such that, for all $t\in[0,T]$, $x,x'\in\R^n$ and controls $u,u'$,
\[
\begin{aligned}
&|f(t,x,u)-f(t,x',u')| \\
&\quad\leq L_f\bigl((\phi_{\theta_f}(x)+\phi_{\theta_f}(x'))\|x-x'\| \\
&\qquad\quad + (1+\|u\|+\|u'\|)\|u-u'\|\bigr),\\
&|g(x)-g(x')| \leq L_f\,(\phi_{\theta_f}(x)+\phi_{\theta_f}(x'))\|x-x'\|,
\end{aligned}
\]
where the norm of the controls is that of the space in which they take values, $\Ltwo(\partial\Omega)$ in this section and $U$ in Section~\ref{sec:variational}, and $t\mapsto f(t,0,0)$ is bounded. If $\theta_f>0$, we assume in addition that $\sigma$ is bounded and that the drift grows at most linearly in $x$, uniformly in the observation: there exists $C>0$ such that $\|\sigma(t,x,y)\|\leq C$ and $\|a(t,x,y)\|\leq C(1+\|x\|)$ for all $(t,x,y)$.
\end{hypothesis}

For $\theta_f=0$, $\phi_0(x)=1+\|x\|$ and Assumption~\ref{hyp:reward} only allows quadratic growth, as in Section~\ref{sec:lq}. The additional conditions for $\theta_f>0$ hold when the observation enters the drift through a bounded function, as the saturated coupling of Section~\ref{subsec:disk}, and when the noise is multiplicative but bounded. They cannot be dropped: for the geometric Brownian motion $\mathrm{d}X_t=\sigma X_t\,\mathrm{d}W_t$, $X_t$ is log-normal and $\E e^{\theta|X_t|}=+\infty$ for every $\theta>0$, so that an exponential utility may lead to an infinite criterion. Under these conditions, all the exponential moments of the state are bounded uniformly with respect to the control.

\begin{lemma}[Exponential moments]
\label{lem:expmoments}
Assume that $\sigma$ is bounded and that $\|a(t,x,y)\|\leq C(1+\|x\|)$ for all $(t,x,y)$. Let $X$ solve $\mathrm{d}X_t=a(t,X_t,y_t)\,\mathrm{d}t+\sigma(t,X_t,y_t)\,\mathrm{d}W_t$, $X_0=x_0$, for some progressively measurable observation process $y$. Then, for every $p\geq1$ and $\theta\geq0$, there exists $K>0$, depending only on $C$, $\sup\|\sigma\|$, $T$, $p$, $\theta$ and $\|x_0\|$, such that $\E\bigl[\sup_{t\in[0,T]}\phi_\theta(X_t)^p\bigr]\leq K$. In particular, $K$ does not depend on $y$, hence on the control.
\end{lemma}

\begin{proof}
Let $M_t:=\int_0^t\sigma(s,X_s,y_s)\,\mathrm{d}W_s$. Since $\|X_t\|\leq\|x_0\|+C\int_0^t(1+\|X_s\|)\,\mathrm{d}s+\sup_{s\leq T}\|M_s\|$, Gronwall's lemma gives $\sup_{t\leq T}\|X_t\|\leq e^{CT}\bigl(\|x_0\|+CT+\sup_{t\leq T}\|M_t\|\bigr)$. Each component of $M$ is a continuous martingale whose quadratic variation is bounded by $s_\sigma^2T$, with $s_\sigma:=\sup\|\sigma\|$, so that, by the exponential martingale inequality, $\mathbb{P}\bigl(\sup_{t\leq T}|M^i_t|\geq r\bigr)\leq2e^{-r^2/(2s_\sigma^2T)}$. The supremum of $\|M\|$ thus has Gaussian tails, and $\E e^{\kappa\sup_t\|M_t\|}<+\infty$ for every $\kappa>0$, with a bound that only depends on $s_\sigma$, $T$, $\kappa$ and the dimension. Since $\phi_\theta(x)^p\leq c_p e^{p(\theta+1)\|x\|}$, the result follows.
\end{proof}

Under Assumption~\ref{hyp:reward}, the difference of two criteria is controlled by the Cauchy-Schwarz inequality,
\[
\begin{aligned}
&\E\bigl[(\phi_{\theta_f}(X)+\phi_{\theta_f}(X'))\|X-X'\|\bigr] \\
&\quad\leq\bigl(\E(\phi_{\theta_f}(X)+\phi_{\theta_f}(X'))^2\bigr)^{1/2}\bigl(\E\|X-X'\|^2\bigr)^{1/2},
\end{aligned}
\]
where the first factor is bounded by the second moments of the state if $\theta_f=0$, with a bound that depends on the control through its $L^2$ norm, and by Lemma~\ref{lem:expmoments}, uniformly in the control, if $\theta_f>0$; this is how it is used in the error bounds of Section~\ref{sec:variational}.

\begin{proposition}[Well-posedness]
\label{prop:wp-general}
Under Assumption~\ref{hyp:lip-trace}, for every $u\in\mathcal{U}$, \eqref{Pb5} admits a unique solution $(X,\rho)$, where $\rho$ is a mild solution and $X$ a strong solution, and the trace $\gamma_0\rho$ belongs to $\Ltwo(0,T;\Ltwo(\partial\Omega))$ and depends linearly and continuously on $u$.
\end{proposition}

\begin{proof}
\citet[Theorem~1.141]{fabbri_stochastic_2017}, applied to the equation of $\rho$ alone with $\beta\in\left]\frac14,\frac12\right[$, gives a unique mild solution $\rho$. The forcing term $(-A^\lambda_N)N_\lambda u$ belongs to $\Ltwo\bigl(0,T;\mathcal{D}((-A^\lambda_N)^{-1/4-\epsilon})\bigr)$, so that, by the $\Ltwo$ maximal regularity of the self-adjoint operator $A_N$, the part of $\rho$ due to the control belongs to $\Ltwo\bigl(0,T;H^{3/2-2\epsilon}(\Omega)\bigr)$, and its trace to $\Ltwo(0,T;\Ltwo(\partial\Omega))$. The free part $e^{tA_N}\rho_0$ belongs to $\Ltwo\bigl(0,T;\mathcal{D}((-A_N^\lambda)^{1/2})\bigr)=\Ltwo(0,T;H^1(\Omega))$ by the energy estimate, for any $\rho_0\in\Ltwo(\Omega)$, so that its trace also belongs to $\Ltwo(0,T;\Ltwo(\partial\Omega))$. Then $X$ solves a finite-dimensional stochastic differential equation with Lipschitz coefficients, driven by this progressively measurable input.
\end{proof}

\subsection{Dynamic programming and HJB equation}
The value function is
\[
\begin{aligned}
V(t,x,\rho) := \sup_{u\in\mathcal{U}_t} \E\Bigl[&\int_t^Tf(s,X_s,u_s)\,\mathrm{d}s + g(X_T) \\
&\Big| \ X_t = x, \rho_t = \rho\Bigr].
\end{aligned}
\]
The dynamic programming principle of \citet[Theorem~2.24 and Section~2.6.2]{fabbri_stochastic_2017} only requires that the state equation admit, for every admissible control, a solution that is unique in law, and that the rewards $f$ and $g$ be Borel measurable and bounded from above. The first condition follows from Proposition~\ref{prop:wp-general}, since pathwise uniqueness and strong existence imply uniqueness in law. The second one is not implied by Assumption~\ref{hyp:reward}; it holds on the disk (Section~\ref{subsec:disk}), while the benchmark of Section~\ref{sec:lq} is treated by direct verification. Under the second one, $V$ satisfies, for all $0\leq t < \tau \leq T$,
\begin{equation}
\label{DPP}
\begin{aligned}
V(t,x,\rho) = \sup_{u\in\mathcal{U}_t} \ \E\Bigl[& \int_t^\tau f(s,X_s, u_s)\,\mathrm{d}s + V(\tau,X_\tau,\rho_\tau) \\
&\Big| \ X_t = x, \rho_t = \rho\Bigr],
\end{aligned}
\end{equation}
from which follows, formally, the Hamilton-Jacobi-Bellman equation
\begin{equation}
\label{HJB21}
\left\{ \begin{aligned}
     &\partial_t v + \langle \rho, A_N D_\rho v\rangle + \bigl\langle a(t,x,\gamma_0\rho), D_xv \bigr\rangle \\
     &\quad + \tfrac{1}{2}\operatorname{Tr}\bigl[\sigma\sigma^*(t,x,\gamma_0\rho)D^2_{xx}v\bigr] \\
     &\quad + \sup_{u\in\Lambda} \ \Bigl(\bigl\langle B_\lambda u,(-A_N^\lambda)^{\beta}D_\rho v  \bigr\rangle + f(t,x,u) \Bigr) =   0,  \\
     &v(T,x,\rho) = g(x).
\end{aligned} \right.
\end{equation}
The term $\langle \rho, A_N D_\rho v\rangle$ is written in this form so that it makes sense for $\rho\in\Ltwo(\Omega)$, for test functions whose gradient $D_\rho v$ takes values in $\mathcal{D}(A_N)$, as in \citet[Chapter~3]{fabbri_stochastic_2017}; the Hamiltonian moreover requires $D_\rho v\in\mathcal{D}((-A_N^\lambda)^\beta)$. The equation is degenerate, since the noise only acts on $X$, and classical solutions cannot be expected. One therefore uses viscosity solutions, with the class of test functions of \citet[Chapter~3]{fabbri_stochastic_2017}. When $V$ is continuous, the dynamic programming principle implies, by the standard argument, that $V$ is a viscosity solution of \eqref{HJB21}.

We do not claim the uniqueness of this viscosity solution. Comparison results for HJB equations in Hilbert spaces, such as those of \citet{Tran2006Viscosity} and \citet[Chapter~3]{fabbri_stochastic_2017}, rely on structural assumptions on the Hamiltonian: uniqueness of the maximizer in $u$, Lipschitz and monotonicity conditions with respect to the gradient, and continuity with respect to the state. The last condition does not hold as such on $\tilde{\mathcal{H}}$: the coefficients depend on $\rho$ through the trace $\gamma_0\rho$, which is not continuous on $\Ltwo(\Omega)$. These results therefore do not apply directly. Uniqueness would follow from comparison results established on a state space on which the trace is continuous, for instance $\R^n\times\mathcal{D}\bigl((-A_N^\lambda)^{\gamma}\bigr)$ with $\gamma>1/4$, provided the above structural assumptions hold, which is the case for the maximizer when the control set $\Lambda$ is compact; we do not pursue this question here.

\begin{remark}[Non-compact control sets]
\label{rem:noncompact}
In the linear-quadratic case, $\Lambda$ is a whole space and is not compact. The maximizer is however explicit: if $f(t,x,u) = f_0(t,x) - \frac12\|u\|^2$, then $u^* = B_\lambda^*(-A_N^\lambda)^{\beta}D_\rho v$, which is bounded as long as $D_\rho v$ is bounded in $\mathcal{D}\bigl((-A_N^\lambda)^\beta\bigr)$. With an \textit{a priori} bound on $D_\rho V$, as in the explicit solution of Section~\ref{sec:lq}, the optimal feedback takes values in a closed ball $\Lambda_R\subset\Lambda$, and $\Lambda$ can be replaced by $\Lambda_R$ without changing the value function, which is also consistent with the physical limits of the actuators.
\end{remark}

\section{Numerical resolution through variational analysis}
\label{sec:variational}

We now adapt the approach developed in Section~\ref{sec:lq}, \textit{i.e.} bringing the control inside the domain in order to work in a space where $A$ is diagonalizable. The main difficulty is that, in higher dimension, the lifting is no longer given by explicit Sturm-Liouville problems. We thus reformulate the boundary problem in weak form, following \citet{lions1972non}, which moves the control inside the domain, and we then apply the same arguments as in Section~\ref{sec:lq}. Numerically, only the projections of the lifting of finitely many boundary basis functions are needed; they are explicit on simple geometries, and can be computed with a standard elliptic solver otherwise.

Consider system \eqref{eq:intro-system}, where $A$ is of order $k_A$ and the boundary operator $\mathcal{B}$ is a differential operator on $\partial \Omega$ of order $m < k_A$. We define the following space:

\begin{definition}
\label{def:A0}
    We denote $\mathcal{D}(A_0) := \{\rho\in H^{k_A}(\Omega) \ | \ \mathcal{B}\rho = 0\}$, and $A_0$ the restriction of $A$ to $\mathcal{D}(A_0)$. We assume that $A_0$ is self-adjoint and that $\lambda I - A_0$ is positive for some $\lambda\in\R$.
\end{definition}

This is the space of functions with zero boundary condition, which is also the natural space for the diagonalization of elliptic operators. Let $\mathcal{H} = \Ltwo(\Omega)$ and $U := H^{k_A - m - 1/2}(\partial \Omega)$. Green's formula associates with $\mathcal{B}$ a boundary operator $\mathcal{T}$ such that, for $\rho\in H^{k_A}(\Omega)$ and $\varphi\in\mathcal{D}(A_0)$,
\[
\langle A\rho,\varphi\rangle = \langle\rho, A\varphi\rangle + \langle \mathcal{B}\rho, \mathcal{T}\varphi\rangle_{\Ltwo(\partial\Omega)}.
\]
For instance, for $A=\Delta$ and $\mathcal{B}=\partial_\nu$, $\mathcal{T}=\gamma_0$ is the trace operator. We now define the concept of solution that will guide our approach hereafter:

\begin{definition}[Variational solution]
    Let $(u_t)_{t\in [0,T]} \in \Ltwo([0,T], U)$. We say that $\rho \in \Ltwo([0,T],\mathcal{H})$, with $\dot\rho\in \Ltwo([0,T],\mathcal{D}(A_0)')$, is a variational solution to the evolution equation
    \[ \left\{\begin{array}{l}
         \partial_t \rho = A\rho,  \\
          \mathcal{B}\rho_t = u_t,
    \end{array}\right.\]
    when for any test function $\varphi \in \mathcal{D}(A_0)$ we have
    \[ \langle \dot{\rho}_t, \varphi \rangle - \langle \rho_t, A_0\varphi \rangle =  \langle u_t,\mathcal{T}\varphi \rangle .\]
\end{definition}

For this part, we assume that $A$, $u$ and $\mathcal{B}$ are such that a unique solution to this equation exists. Since $A$ is elliptic, there exists $\lambda > 0$ such that for any $\gamma \in U$, the equation
\[\left\{ \begin{array}{l}
     A\rho = \lambda \rho,  \\
      \mathcal{B}\rho = \gamma,
\end{array} \right.\]
admits a unique solution. We denote this solution by $N_\lambda \gamma$. By Green's formula, for any $\varphi \in \mathcal{D}(A_0)$, we have
\[\langle N_\lambda \gamma,  \lambda \varphi - A_0\varphi \rangle =  \langle\gamma,  \mathcal{T}\varphi \rangle .\]
If $\rho$ is a variational solution and $u \in H^1([0,T], U)$, this identity shows that $\tilde{\rho} := \rho - N_\lambda u$ is a variational solution, with homogeneous boundary condition $\mathcal{B}\tilde\rho_t=0$, of
\begin{equation}
    \label{var}
    \partial_t \tilde{\rho}_t - A_0\tilde{\rho}_t =  \lambda N_\lambda u_t -  \partial_t(N_\lambda u_t) .
\end{equation}

As in Section~\ref{sec:lq}, the time derivative of the control appears in the forcing term. For $\alpha>0$, we denote by $\mathcal{V}$ the set of $U$-valued progressively measurable processes $w$ such that $\E\int_0^T\|w_t\|_U^2\,\mathrm{d}t<+\infty$, and restrict ourselves to controls $u$ such that $\mathrm{d}u_t = (\alpha u_t + w_t)\,\mathrm{d}t$, $u_0=0$, with $w\in\mathcal{V}$. We denote by
\[
\tilde{\mathcal{U}} := \Bigl\{u=\Bigl(\int_0^te^{\alpha(t-s)}w_s\,\mathrm{d}s\Bigr)_{t\in[0,T]} \ \Big| \ w\in\mathcal{V}\Bigr\}
\]
the set of these controls, \textit{i.e.} the $U$-valued progressively measurable controls that vanish at $t=0$ and are absolutely continuous in time with $\E\int_0^T\|\dot u_t\|_U^2\,\mathrm{d}t<+\infty$; the map $w\mapsto u$ is a bijection from $\mathcal{V}$ onto $\tilde{\mathcal{U}}$, with inverse $u\mapsto\dot u-\alpha u$. We thus rewrite problem \eqref{eq:intro-system}--\eqref{eq:intro-cost} as
\begin{equation}
\label{mod_prob}
    \left\{\begin{aligned}
     & \sup_{w\in\mathcal{V}} \ \E\Bigl[\int_0^T \bigl(f(t,X_t,u_t) - \tfrac{\delta}{2} \|w_t\|_U^2 \bigr)\mathrm{d}t + g(X_T)\Bigr],  \\
     & \mathrm{d}X_t = a(t,X_t,y_t)\,\mathrm{d}t + \sigma(t,X_t,y_t)\,\mathrm{d}W_t, \\
     & \partial_t \tilde{\rho}_t -A_0\tilde{\rho}_t = (\lambda - \alpha) N_\lambda u_t - N_\lambda w_t,  \\
     & \mathrm{d}u_t = (\alpha u_t + w_t)\,\mathrm{d}t, \quad u_0 = 0, \\
     & y_t := C(\tilde{\rho}_t + N_\lambda u_t).
\end{aligned}\right.
\end{equation}

As in Section~\ref{sec:lq}, the penalization $\delta>0$ ensures that the Hamiltonian admits a maximizer, and $u_0=0$ is a convention; it could also be optimized, as in \citet{velho2025}.

The well-posedness of \eqref{mod_prob} follows from the ellipticity of $A$. Indeed, since $A$ is uniformly elliptic (Section~\ref{subsec:spde}) and $A_0$ is self-adjoint with $\lambda I-A_0$ positive (Definition~\ref{def:A0}), $A_0$ generates an analytic semigroup on $\mathcal{H}$, and the elliptic regularity of the problem defining $N_\lambda$ gives $N_\lambda\in\mathcal{L}(U,H^{k_A}(\Omega))$, in particular $N_\lambda\in\mathcal{L}(U,\mathcal{H})$. The forcing term of the equation of $\tilde\rho$ is thus square integrable in time with values in $\mathcal{H}$, so that, by the energy estimate, $\tilde\rho\in L^2\bigl(0,T;\mathcal{D}((\lambda I-A_0)^{1/2})\bigr)$ for $\rho_0\in\mathcal{H}$; the observation $y$ is then square integrable in time, and $X$ solves a stochastic differential equation with Lipschitz coefficients driven by $y$. We have the standard result:

\begin{proposition}[Well-posedness]
\label{prop:wp}
   Let $w \in \mathcal{V}$, and assume that the coefficients $a$ and $\sigma$ satisfy Assumption~\ref{hyp:lip-trace}, and that the observation operator $C$ is bounded from $\mathcal{D}\bigl((\lambda I-A_0)^{1/2}\bigr)$ to $\R^q$ and $CN_\lambda$ from $U$ to $\R^q$. Then \eqref{mod_prob} admits a unique solution $(X,\tilde{\rho},u)$ and there exists $K>0$ such that
   \[
   \begin{aligned}
   &\E\Bigl[\sup_{t\in [0,T]} \bigl(\|X_t\|^2 + \|\tilde{\rho}_t\|^2_{\mathcal{H}} + \|u_t\|^2_{U}\bigr)\Bigr] \\
   &\quad\leq K\Bigl(1+\|\rho_0\|^2_{\mathcal{H}} + \|x_0\|^2 + \E\int_0^T \|w_t\|^2_U\,\mathrm{d}t\Bigr).
   \end{aligned}
   \]
\end{proposition}

The restriction to $\tilde{\mathcal{U}}$ and the penalization change the control problem. The following result shows that they do not change its value in the limit $\delta\to0$. We denote by $J(u):=\E\bigl[\int_0^Tf(t,X_t,u_t)\,\mathrm{d}t+g(X_T)\bigr]$ the criterion of the original problem \eqref{eq:intro-system}--\eqref{eq:intro-cost}, by $V:=\sup_{u}J(u)$ its value, where the supremum is taken over the progressively measurable processes $u\in L^2(\Omega_{\mathbb{P}}\times[0,T];U)$ with values in a set $\Lambda_U\subset U$, and by $V_\delta$ the value of \eqref{mod_prob}, where the supremum is taken over the controls $w\in\mathcal{V}$ such that $u\in\tilde{\mathcal{U}}$ takes values in $\Lambda_U$. The control set $\Lambda_U$ plays the role of the set $\Lambda\subset\Ltwo(\partial\Omega)$ of Section~\ref{sec:general}, but is a subset of $U$; starting from a set $\Lambda$ closed and convex in $\Ltwo(\partial\Omega)$, one can take $\Lambda_U:=\Lambda\cap U$, which is closed in $U$, since $U\hookrightarrow\Ltwo(\partial\Omega)$ continuously, and convex. For $u\in L^2(0,T;U)$, we denote by $\rho^u$ the solution of the boundary control problem, so that the observation is $C\rho^u$.

\begin{proposition}[Convergence of the penalized problem]
\label{prop:delta}
Assume that $\Lambda_U$ is closed and convex in $U$ with $0\in\Lambda_U$, that the affine map $u\mapsto C\rho^u$ is continuous from $L^2(0,T;U)$ into $L^2(0,T;\R^q)$, that $a$ and $\sigma$ satisfy Assumption~\ref{hyp:lip-trace} and that $f$ and $g$ satisfy Assumption~\ref{hyp:reward}. Then $\delta\mapsto V_\delta$ is non-increasing, $V_\delta\leq V$ for every $\delta>0$, and
\[
V_\delta \underset{\delta\to0}{\longrightarrow} V .
\]
\end{proposition}

\begin{proof}[Sketch]
Any admissible $w$ yields an admissible control $u$ of the original problem and the penalization is non-positive, which gives $V_\delta\leq V$ and the monotonicity. The criterion $J$ is continuous on $L^2(\Omega_{\mathbb{P}}\times[0,T];U)$: the continuity of $u\mapsto C\rho^u$, the Burkholder-Davis-Gundy inequality and Gronwall's lemma give the continuity of $u\mapsto X$ in $L^2(\Omega_{\mathbb{P}};\mathcal{C}([0,T];\R^n))$, and the second moments of $X$ and $u$ are bounded on bounded sets, as well as the moments of $\phi_{\theta_f}(X)$ (Lemma~\ref{lem:expmoments} if $\theta_f>0$), so that Assumption~\ref{hyp:reward} and the Cauchy-Schwarz inequality conclude. Let $u^\varepsilon$ be an $\varepsilon$-optimal control, extended by $0$ for $t<0$. Its causal average $\tilde u^h_t := h^{-1}\int_{t-h}^t u^\varepsilon_s\,\mathrm{d}s$ is adapted, takes values in $\Lambda_U$, is absolutely continuous with $\tilde u^h_0=0$, and converges to $u^\varepsilon$ in $L^2$ as $h\to0$. For $h$ small enough, $w:=\dot{\tilde u}^h-\alpha\tilde u^h$ is admissible, the corresponding control is $\tilde u^h$, and $V_\delta \geq J(\tilde u^h) - \frac{\delta}{2}\E\int_0^T\|w_t\|^2_U\,\mathrm{d}t \geq V-2\varepsilon-\frac{\delta}{2}\E\int_0^T\|w_t\|^2_U\,\mathrm{d}t$, where the last term does not depend on $\delta$. Letting $\delta\to0$, then $\varepsilon\to0$, concludes.
\end{proof}

The continuity of $u\mapsto C\rho^u$ holds in the examples of this paper. For instance, for a second-order operator with Neumann boundary control and a trace observation, it follows from \citet[Proposition~C.8 and (C.11)]{fabbri_stochastic_2017} and from the $\Ltwo$ maximal regularity of the self-adjoint operator $A_N$, as shown in Section~\ref{subsec:class}.

\subsection{Spectral discretization and algorithm}

Since $A_0$ is self-adjoint with compact resolvent, there exist eigenvalues $\mu_1 \leq \mu_2 \leq \cdots$ of $-A_0$, with $\mu_n \to +\infty$, and associated eigenvectors $(\varphi_k)_{k \geq 1}\subset\mathcal{D}(A_0)$ which form a Hilbert basis of $\mathcal{H}=\Ltwo(\Omega)$ \citep{lions1972non}.

In the numerical framework, it is also necessary to discretize the control $w$. Consider $(\tau_j)_{j \geq 1}$ a Hilbert basis of $\Ltwo(\partial \Omega)$ composed of $C^\infty$ functions, and write
\[w = \sum_{j \geq 1}w_j\tau_j, \qquad u = \sum_{j\geq1} q_j\tau_j .\]
We then denote by $w^L$ and $u^L$ the truncations of these sums to order $L$. Similarly, we approximate $\tilde\rho$ by $\tilde\rho^N=\sum_{k=1}^N r_k\varphi_k$, and we introduce the reduced lifting matrix
\[
M_{kj} := \langle N_\lambda\tau_j, \varphi_k\rangle_{\Ltwo(\Omega)}, \qquad 1\leq k\leq N, \quad 1\leq j\leq L.
\]
Projecting \eqref{mod_prob} on $\varphi_1,\dots,\varphi_N$ and $\tau_1,\dots,\tau_L$ gives the finite-dimensional dynamics
\[
\begin{aligned}
\dot r_k &= -\mu_k r_k + \sum_{j=1}^L M_{kj}\bigl((\lambda-\alpha)q_j - w_j\bigr), \\
\dot q_j &= \alpha q_j + w_j .
\end{aligned}
\]
We can thus approximate the Hamilton-Jacobi-Bellman equation associated with the problem by
\begin{equation}
\label{HJB_reduced}
\left\{ \begin{aligned}
&\partial_t v + \langle a(t,x,y), D_x v\rangle + \tfrac{1}{2}\operatorname{Tr}\bigl(\sigma\sigma^*(t,x,y)D^2_{xx}v\bigr) \\
&\quad + \sum_{k=1}^N\Bigl(-\mu_k r_k + (\lambda-\alpha)\sum_{j=1}^L M_{kj}q_j\Bigr)\partial_{r_k}v \\
&\quad + \alpha\sum_{j=1}^L q_j\,\partial_{q_j}v + f(t,x,u^L) \\
&\quad + \sup_{w\in\R^L}\Bigl(\sum_{j=1}^L w_j\Bigl(\partial_{q_j}v - \sum_{k=1}^N M_{kj}\,\partial_{r_k}v\Bigr) \\
&\hspace{4.5em} - \frac{\delta}{2}\|w\|^2\Bigr) = 0, \\
&v(T,x,r,q) = g(x),
\end{aligned} \right.
\end{equation}
where $r=(r_1,\dots,r_N)$, $q=(q_1,\dots,q_L)$ and $y := C\bigl(\sum_{k=1}^N r_k\varphi_k + \sum_{j=1}^L q_j N_\lambda\tau_j\bigr)$. The supremum is attained at $w_j^* = \frac1\delta\bigl(\partial_{q_j}v - \sum_{k} M_{kj}\,\partial_{r_k}v\bigr)$.

In the one-dimensional example of Section~\ref{sec:lq}, the boundary consists of two points, $N_\lambda\tau_i = \psi^i$ and $M_{ki}=\psi^i_k$, and the choice $\alpha=\lambda$ cancels the term $(\lambda-\alpha)M_{kj}q_j$: equation \eqref{HJB_reduced} then coincides with the truncation of \eqref{HJBLQGspec}. The general construction thus reduces to the explicit one when the lifting is known.

We now quantify the error introduced by the spectral truncation. We denote by $\mathcal{H}_{1/2} := \mathcal{D}\bigl((\lambda I-A_0)^{1/2}\bigr)$, endowed with the norm $\|\rho\|_{\mathcal{H}_{1/2}}^2 := \langle(\lambda I-A_0)\rho,\rho\rangle = \sum_k(\lambda+\mu_k)\langle\rho,\varphi_k\rangle^2$, which satisfies $\|\rho\|_{\mathcal{H}_{1/2}}^2\geq(\lambda+\mu_1)\|\rho\|^2_{\mathcal{H}}$, and we assume that the basis $(\tau_j)$ is also orthogonal in $U$, which is the case for the Fourier basis on the circle.

\begin{theorem}[Precision bound on the truncation]
\label{thm:trunc}
Let $N \in \mathbb{N}$ and $\mu_{N+1}$ be the $(N+1)$-th eigenvalue of $-A_0$, assumed positive. Define $H_N = \operatorname{span}(\varphi_k, 1 \leq k \leq N)$ and $P_N: \mathcal{H} \to H_N$ the orthogonal projection. Assume that:
\begin{enumerate}[label=\roman*.]
    \item $\rho_0 \in \mathcal{H}_{1/2}$;
    \item the observation satisfies $C\in\mathcal{L}(\mathcal{H}_{1/2},\R^q)$ and $CN_\lambda\in\mathcal{L}(U,\R^q)$;
    \item $a$ and $\sigma$ satisfy Assumption~\ref{hyp:lip-trace}, and $f$ and $g$ satisfy Assumption~\ref{hyp:reward}, which includes quadratic costs in $x$ and in $u$ and exponential utilities of $x$.
\end{enumerate}
For $w \in \mathcal{V}$, let $\mathcal{J}(w)$ be the criterion of \eqref{mod_prob}, and $\mathcal{J}^{N,L}(w)$ the criterion of the truncated problem
\[
\left\{\begin{aligned}
     & \mathcal{J}^{N,L}(w) =  \E\Bigl[\int_0^T \bigl(f(t,X^{N,L}_t,u^L_t) - \tfrac{\delta}{2} \|w^L_t\|_U^2 \bigr)\mathrm{d}t \\
     & \hspace{2.2cm} + g(X^{N,L}_T)\Bigr],  \\
     & \mathrm{d}X^{N,L}_t = a\bigl(t,X^{N,L}_t,y^{N,L}_t\bigr)\,\mathrm{d}t + \sigma\bigl(t,X^{N,L}_t,y^{N,L}_t\bigr)\,\mathrm{d}W_t, \\
     & \partial_t \tilde{\rho}^N_t -A_0\tilde{\rho}^N_t = P_N\bigl((\lambda - \alpha) N_\lambda u^L_t - N_\lambda w^L_t\bigr), \\
     & \mathrm{d}u^L_t = (\alpha u^L_t + w^L_t)\,\mathrm{d}t, \quad u^L_0 = 0, \quad \tilde\rho^N_0 = P_N\rho_0,  \\
     & y^{N,L}_t := C(\tilde{\rho}^N_t + N_\lambda u^L_t).
\end{aligned}\right.
\]
Then there exists $C_0>0$, independent of $N$ and $L$ and depending on $w$ only through $\E\int_0^T\|w_t\|^2_U\,\mathrm{d}t$, such that
\[
\begin{aligned}
&|\mathcal{J}(w) - \mathcal{J}^{N,L}(w)|^2 \\
&\quad\leq C_0\Bigl(\E\int_0^T\|w_t - w^L_t\|^2_U\,\mathrm{d}t + \mu_{N+1}^{-1}\Bigr).
\end{aligned}
\]
\end{theorem}

\begin{proof}
Here $c$ denotes a constant independent of $N$ and $L$, which may change from line to line. Since the projection on $(\tau_j)_{j\leq L}$ commutes with the equation of $u$, $u_t-u^L_t=\int_0^te^{\alpha(t-s)}(w_s-w^L_s)\,\mathrm{d}s$, so that, by the Cauchy-Schwarz inequality,
\begin{equation}
\label{eq:u-uL}
\int_0^T\|u_t-u^L_t\|^2_U\,\mathrm{d}t \leq T^2e^{2\alpha T}\int_0^T\|w_t-w^L_t\|^2_U\,\mathrm{d}t,
\end{equation}
and similarly for $u^L$ and $w^L$. Let $\tilde\rho^{(2)}$ solve the equation of $\tilde\rho$ with $(u^L,w^L)$ instead of $(u,w)$ and the same initial condition, and $\tilde\rho^{(1)} := \tilde\rho-\tilde\rho^{(2)}$. Since $P_N$ commutes with $A_0$, $P_N\tilde\rho^{(2)} = \tilde\rho^N$, hence $\tilde\rho-\tilde\rho^N = \tilde\rho^{(1)} + (I-P_N)\tilde\rho^{(2)}$.

\textit{Energy estimate.} $\tilde\rho^{(1)}$ solves $\partial_t\tilde\rho^{(1)} - A_0\tilde\rho^{(1)} = \mathcal{G}^{(1)} := (\lambda-\alpha)N_\lambda(u-u^L) - N_\lambda(w-w^L)$, $\tilde\rho^{(1)}_0=0$. Taking the scalar product with $\tilde\rho^{(1)}$ and writing $-A_0 = (\lambda I-A_0)-\lambda I$,
\[
\tfrac12\tfrac{\mathrm{d}}{\mathrm{d}t}\|\tilde\rho^{(1)}_t\|^2 + \|\tilde\rho^{(1)}_t\|^2_{\mathcal{H}_{1/2}} \leq \bigl(\lambda+\tfrac12\bigr)\|\tilde\rho^{(1)}_t\|^2 + \tfrac12\|\mathcal{G}^{(1)}_t\|^2 ,
\]
and Gronwall's lemma, the boundedness of $N_\lambda$ and \eqref{eq:u-uL} give
\[
\sup_{t\in[0,T]}\|\tilde\rho^{(1)}_t\|^2 + \int_0^T\|\tilde\rho^{(1)}_t\|^2_{\mathcal{H}_{1/2}}\,\mathrm{d}t \leq c\int_0^T\|w_t-w^L_t\|^2_U\,\mathrm{d}t .
\]

\textit{Spectral estimate.} Let $\mathcal{G}^{(2)} := (\lambda-\alpha)N_\lambda u^L - N_\lambda w^L$, and $\rho_{0,k}$, $\mathcal{G}^{(2)}_k$ the coefficients on $\varphi_k$. For $k>N$, $\langle\tilde\rho^{(2)}_t,\varphi_k\rangle = e^{-\mu_kt}\rho_{0,k} + \int_0^te^{-\mu_k(t-s)}\mathcal{G}^{(2)}_k(s)\,\mathrm{d}s$. Since $\int_0^Te^{-2\mu_kt}\mathrm{d}t\leq\frac{1}{2\mu_k}$ and, by Young's convolution inequality, the $L^2(0,T)$ norm of the convolution is bounded by $\mu_k^{-1}\|\mathcal{G}^{(2)}_k\|_{L^2(0,T)}$,
\[
\begin{aligned}
&\int_0^T\|(I-P_N)\tilde\rho^{(2)}_t\|^2_{\mathcal{H}_{1/2}}\,\mathrm{d}t \\
&\leq \sum_{k>N}\frac{\lambda+\mu_k}{\mu_k}\Bigl(\rho_{0,k}^2 \\
&\hspace{3em} + \frac{2}{\mu_k}\int_0^T|\mathcal{G}^{(2)}_k|^2\,\mathrm{d}t\Bigr) \\
&\leq \tfrac{c}{\mu_{N+1}}\bigl(\|\rho_0\|_{\mathcal{H}_{1/2}}^2 +\textstyle\int_0^T\|w_t\|^2_U\,\mathrm{d}t\bigr),
\end{aligned}
\]
using $\rho_{0,k}^2\leq(\lambda+\mu_k)\rho_{0,k}^2/\mu_{N+1}$ and $(\lambda+\mu_k)/\mu_k\leq 1+\lambda/\mu_{N+1}$ for $k>N$. The regularity gained in $L^2(0,T;\mathcal{H}_{1/2})$ thus compensates the unboundedness of the observation.

\textit{Conclusion.} The observations of the two systems differ by $C\bigl(\tilde\rho^{(1)}_t+(I-P_N)\tilde\rho^{(2)}_t\bigr) + CN_\lambda(u_t-u^L_t)$. By assumption~ii, the two previous estimates and \eqref{eq:u-uL}, the expectation of its squared $L^2(0,T)$ norm is bounded by $c\bigl(\E\int_0^T\|w_t-w^L_t\|^2_U\mathrm{d}t+\mu_{N+1}^{-1}\bigr)$. The Burkholder-Davis-Gundy inequality, Assumption~\ref{hyp:lip-trace} and Gronwall's lemma give the same bound for $\E\sup_{t}\|X_t-X^{N,L}_t\|^2$. The second moments of $X$, $X^{N,L}$, $u$ and $u^L$ are bounded by Proposition~\ref{prop:wp}, uniformly in $N$ and $L$, since $P_N$ and the projection on $(\tau_j)_{j\leq L}$ are contractions; the bound depends on $w$ only through $\E\int_0^T\|w_t\|^2_U\,\mathrm{d}t$. If $\theta_f>0$, the moments of $\phi_{\theta_f}(X)$ and $\phi_{\theta_f}(X^{N,L})$ are bounded by Lemma~\ref{lem:expmoments}, uniformly in $N$, $L$ and $w$, since the truncated state equation has the same coefficients $a$ and $\sigma$. Finally, since $(\tau_j)$ is orthogonal in $U$, $\|w_t\|_U^2-\|w^L_t\|_U^2=\|w_t-w^L_t\|_U^2$, and Assumption~\ref{hyp:reward}, the moment bounds and the Cauchy-Schwarz inequality conclude.
\end{proof}

\begin{remark}
\label{rem:trace-rate}
Assumption~ii of Theorem~\ref{thm:trunc} holds when $C$ involves the trace of the state, as in Section~\ref{subsec:class}. Indeed, $\mathcal{H}_{1/2}=\mathcal{D}\bigl((\lambda I-A_0)^{1/2}\bigr)\subset H^{k_A/2}(\Omega)$ with $k_A/2\geq1>1/2$, so that the trace is continuous on $\mathcal{H}_{1/2}$, and $\gamma_0N_\lambda$ is bounded on $U$ by elliptic regularity. In other words, the trace is bounded on the space in which the state evolves, thanks to the regularity of the initial condition and to the parabolic smoothing, which is quantified in the proof by the $L^2(0,T;\mathcal{H}_{1/2})$ estimates. The rate $\mu_{N+1}^{-1}$ is therefore preserved for boundary observations.
\end{remark}

Theorem~\ref{thm:trunc} bounds the error on the criterion for a given control, and the term $\E\int_0^T\|w_t-w^L_t\|^2_U\,\mathrm{d}t$ is not uniform with respect to $w$. For controls with values in the first $L$ boundary modes, this term vanishes, which yields a bound on the value function.

\begin{cor}[Truncation error on the value function]
\label{cor:value-trunc}
Assume, in addition to the assumptions of Theorem~\ref{thm:trunc}, that $f(t,x,u)\leq C_f(1+\|x\|)$ and $g(x)\leq C_f(1+\|x\|)$ for some $C_f>0$, which holds in particular for the non-positive rewards of Section~\ref{subsec:disk}. Let $\mathcal{V}^L$ be the set of controls $w\in\mathcal{V}$ with values in $\operatorname{span}(\tau_1,\dots,\tau_L)$, and let
\[
V^L := \sup_{w\in\mathcal{V}^L}\mathcal{J}(w), \qquad V^{N,L} := \sup_{w\in\mathcal{V}^L}\mathcal{J}^{N,L}(w)
\]
be the values of \eqref{mod_prob} and of its spectral truncation when the control is restricted to $L$ boundary modes. Then there exists $C_V>0$, independent of $N$, such that
\[
|V^L-V^{N,L}| \leq C_V\,\mu_{N+1}^{-1/2} .
\]
\end{cor}

\begin{proof}
For $w\in\mathcal{V}^L$, $w=w^L$, and Theorem~\ref{thm:trunc} gives $|\mathcal{J}(w)-\mathcal{J}^{N,L}(w)|^2\leq C_0\mu_{N+1}^{-1}$, where $C_0$ only depends on a bound $R^2$ of $\E\int_0^T\|w_t\|_U^2\,\mathrm{d}t$. By Proposition~\ref{prop:wp}, uniformly in $N$, $\mathcal{J}(w)$ and $\mathcal{J}^{N,L}(w)$ are bounded by $c_1\bigl(1+(\E\int_0^T\|w_t\|^2_U\,\mathrm{d}t)^{1/2}\bigr) - \frac{\delta}{2}\E\int_0^T\|w_t\|^2_U\,\mathrm{d}t$, while $\mathcal{J}(0),\mathcal{J}^{N,L}(0)\geq -c_2$, since $|f(t,x,0)|+|g(x)|\leq c\,\phi_{\theta_f}(x)^2$ by Assumption~\ref{hyp:reward} and the moments of $\phi_{\theta_f}(X)$ are bounded uniformly in $N$ (Proposition~\ref{prop:wp} if $\theta_f=0$, Lemma~\ref{lem:expmoments} if $\theta_f>0$). Both suprema can thus be restricted to controls with $\E\int_0^T\|w_t\|^2_U\,\mathrm{d}t\leq R^2$, with $R$ independent of $N$.
\end{proof}

The gap due to the restriction of the control to $L$ boundary modes vanishes as $L\to\infty$: the proof of Theorem~\ref{thm:trunc}, with $P_N=I$, gives $|\mathcal{J}(w)-\mathcal{J}(w^L)|^2\leq C_0\,\E\int_0^T\|w_t-w^L_t\|^2_U\,\mathrm{d}t$, which tends to $0$ for an $\varepsilon$-optimal $w$, so that $V^L\to\sup_{w\in\mathcal{V}}\mathcal{J}(w)$. A bound on the controls in $L^2(0,T;U)$ does not give a rate, since their energy may be carried by the modes $j>L$. A rate follows from a bound in a smoother space: if the controls satisfy $\E\int_0^T\|w_t\|^2_{H^{s}(\partial\Omega)}\mathrm{d}t\leq R^2$ for some $s$ larger than the regularity index of $U$, then, for the Fourier basis on the circle, $\E\int_0^T\|w_t-w^L_t\|^2_U\,\mathrm{d}t\leq cR^2L^{-2s'}$ with $s'>0$ the regularity gap, and the error on the value is of order $L^{-s'}+\mu_{N+1}^{-1/2}$. Theorem~\ref{thm:trunc} and Corollary~\ref{cor:value-trunc} thus justify the use of an approximate scheme. The bound can be made more explicit with Weyl's law \citep{clark1967asymptotic}: $\mu_N \sim (N/C_L)^{k_A/p}$ as $N\to+\infty$ for some $C_L>0$, where $p$ is the dimension of $\Omega$, so that the truncation error of Theorem~\ref{thm:trunc} behaves like $N^{-k_A/p}$, \textit{e.g.} like $N^{-1}$ for a second-order operator on a two-dimensional domain.

To solve the approximate problem, the reduced lifting matrix $M$ must be computed. Since $N_\lambda$ is linear, only the $L$ functions $N_\lambda\tau_j$ are needed. They are explicit on simple geometries, such as the disk considered in Section~\ref{subsec:disk}; otherwise, they can be computed once and for all by solving $L$ elliptic problems with a standard solver, for instance by finite elements. We denote by $\tilde{N}_{\lambda}\in\mathcal{L}(U,\mathcal{H}_{1/2})$ the resulting approximation of $N_\lambda$, and the following result quantifies the effect of the approximation error $\varepsilon_N:=\|N_\lambda-\tilde N_\lambda\|_{\mathcal{L}(U,\mathcal{H}_{1/2})}$. This norm covers the trace observations of Section~\ref{subsec:class}, through Remark~\ref{rem:trace-rate}; for a second-order operator, $\mathcal{H}_{1/2}$ is equivalent to $H^1(\Omega)$, which is the norm in which finite-element approximations converge.

\begin{cor}[Lifting approximation error]
\label{cor:N}
Let $w \in \mathcal{V}$, $\mathcal{J}(w)$ be the criterion of \eqref{mod_prob} and $\tilde{\mathcal{J}}(w)$ the criterion obtained when $N_\lambda$ is replaced by $\tilde N_\lambda$:
\[
\left\{\begin{aligned}
     & \tilde{\mathcal{J}}(w) =  \E\Bigl[\int_0^T \bigl(f(t,\tilde X_t,u_t) - \tfrac{\delta}{2} \|w_t\|_U^2 \bigr)\mathrm{d}t \\
     & \hspace{2cm} + g(\tilde X_T)\Bigr],  \\
     & \mathrm{d}\tilde{X}_t = a(t,\tilde X_t,\tilde y_t)\,\mathrm{d}t + \sigma(t,\tilde X_t,\tilde y_t)\,\mathrm{d}W_t, \\[1mm]
     & \partial_t \tilde{\rho}_2 -A_0\tilde{\rho}_2 = (\lambda - \alpha) \tilde N_\lambda u_t - \tilde N_\lambda w_t,  \\
     & \mathrm{d}u_t = (\alpha u_t + w_t)\,\mathrm{d}t, \quad u_0 = 0, \\
     & \tilde y_t := C(\tilde{\rho}_{2,t} + \tilde{N}_\lambda u_t).
\end{aligned}\right.
\]
Assume that $\rho_0\in\mathcal{H}$, that $C\in\mathcal{L}(\mathcal{H}_{1/2},\R^q)$ and $CN_\lambda,\,C\tilde N_\lambda\in\mathcal{L}(U,\R^q)$, that $a$ and $\sigma$ satisfy Assumption~\ref{hyp:lip-trace}, and that $f$ and $g$ satisfy Assumption~\ref{hyp:reward}. Then there exists $C_2>0$, depending on $w$ only through $\E\int_0^T\|w_t\|^2_U\,\mathrm{d}t$, such that
\[
|\mathcal{J}(w) - \tilde{\mathcal{J}}(w)|^2 \leq C_2\, \|N_\lambda - \tilde{N}_\lambda\|_{\mathcal{L}(U,\mathcal{H}_{1/2})}^2\,\E\int_0^T \|w_t\|^2_U\,\mathrm{d}t.
\]
In particular, the result applies to observations involving the trace of the state (Remark~\ref{rem:trace-rate}), such as the observation $C\rho=\int_{\Gamma_y}\gamma_0\rho\,\mathrm{d}S$ of Section~\ref{subsec:disk}.
\end{cor}

\begin{proof}[Sketch]
We write $\varepsilon_N:=\|N_\lambda-\tilde N_\lambda\|_{\mathcal{L}(U,\mathcal{H}_{1/2})}$ and denote by $c$ a constant that may change from line to line. The difference $e:=\tilde\rho-\tilde\rho_2$ satisfies $e_0=0$ and solves $\partial_te-A_0e=\mathcal{G}:=(\lambda-\alpha)(N_\lambda-\tilde N_\lambda)u-(N_\lambda-\tilde N_\lambda)w$. Since $\|\cdot\|_{\mathcal{H}}\leq(\lambda+\mu_1)^{-1/2}\|\cdot\|_{\mathcal{H}_{1/2}}$, $\|\mathcal{G}_t\|_{\mathcal{H}}\leq c\,\varepsilon_N(\|u_t\|_U+\|w_t\|_U)$. The energy estimate of the proof of Theorem~\ref{thm:trunc} and $\int_0^T\|u_t\|_U^2\,\mathrm{d}t\leq T^2e^{2\alpha T}\int_0^T\|w_t\|^2_U\,\mathrm{d}t$ then give
\[
\sup_{t\in[0,T]}\|e_t\|^2_{\mathcal{H}}+\int_0^T\|e_t\|^2_{\mathcal{H}_{1/2}}\,\mathrm{d}t\leq c\,\varepsilon_N^2\int_0^T\|w_t\|^2_U\,\mathrm{d}t .
\]
The observations differ by $y_t-\tilde y_t = Ce_t + C(N_\lambda-\tilde N_\lambda)u_t$. The first term is bounded in $L^2(0,T;\R^q)$ by $\|C\|_{\mathcal{L}(\mathcal{H}_{1/2},\R^q)}\bigl(\int_0^T\|e_t\|^2_{\mathcal{H}_{1/2}}\mathrm{d}t\bigr)^{1/2}$, which uses the parabolic smoothing as in Theorem~\ref{thm:trunc}, and the second one pointwise by $\|C\|_{\mathcal{L}(\mathcal{H}_{1/2},\R^q)}\,\varepsilon_N\|u_t\|_U$. Hence $\E\int_0^T\|y_t-\tilde y_t\|^2\,\mathrm{d}t\leq c\,\varepsilon_N^2\,\E\int_0^T\|w_t\|^2_U\,\mathrm{d}t$. The Burkholder-Davis-Gundy inequality, Assumption~\ref{hyp:lip-trace} and Gronwall's lemma give the same bound for $\E\sup_t\|X_t-\tilde X_t\|^2$. The second moments of $X$ and $\tilde X$ are bounded as in Proposition~\ref{prop:wp}, since $CN_\lambda$ and $C\tilde N_\lambda$ are bounded, the moments of $\phi_{\theta_f}(X)$ and $\phi_{\theta_f}(\tilde X)$ by Lemma~\ref{lem:expmoments} if $\theta_f>0$, and Assumption~\ref{hyp:reward} and the Cauchy-Schwarz inequality conclude.
\end{proof}

The resulting procedure is summarized in Algorithm~\ref{alg:final}.

\begin{algorithm}[t]
\caption{Galerkin policy iteration}
\label{alg:final}
\begin{algorithmic}[1]
\Require Truncation orders $N,L$, tolerance $\varepsilon>0$, initial policy $w^{0}$, parameters of Algorithm~\ref{PI}.
\State Compute the liftings $\widetilde{N}_{\lambda}\tau_j$, $1\leq j\leq L$, explicitly or with an elliptic solver, and the matrix $M_{kj}=\langle\widetilde{N}_{\lambda}\tau_j,\varphi_k\rangle$.
\State Build the reduced Hamiltonian $\mathbb{H}_{N,L}$ of \eqref{HJB_reduced}, in the state $y=(x,r,q)$.
\For{$\ell=0,1,\ldots$}
    \State Perform the data, policy evaluation and policy improvement steps of Algorithm~\ref{PI} with $\mathbb{H}_{N,L}$ and the ansatz $v_\theta=g(x)+(T-t)\,\mathrm{NN}_{\theta}(t,y)$.
    \State Stop if $\|w^{\ell+1}-w^{\ell}\|_{\mathcal{D}_{\ell}}\leq\varepsilon$.
\EndFor
\State \Return $v^{\ell+1}$, $w^{\ell+1}$, and the reconstructed control $u=\sum_{j}q_j\tau_j$ and state $\rho=\sum_{k}r_k\varphi_k+\widetilde{N}_{\lambda}u$.
\end{algorithmic}
\end{algorithm}

\begin{remark}[Convergence of policy iteration]
\label{rem:PI-convergence}
Since the terminal condition is imposed exactly, Algorithm~\ref{alg:final} is an approximate version of Howard's algorithm. In finite dimension, when the diffusion matrix is invertible and independent of the control, the drift is bounded relative to the noise and the maximizer of the Hamiltonian is Lipschitz with respect to the gradient, this algorithm converges exponentially fast and is stable with respect to errors in the policy evaluation step \citep{kerimkulov2020exponential}; see also \citet{puterman1981convergence} for earlier convergence results for non-degenerate controlled diffusions. The reduced problem \eqref{HJB_reduced} is finite-dimensional and, thanks to the penalization $\delta$, the maximizer $w^*$ is linear with respect to the gradient. However, the noise only acts on $X$, and the drift of $(r,q)$ is linear, hence unbounded: these results do not apply directly. In the linear-quadratic benchmark of Section~\ref{sec:lq}, the exact policy iteration reduces to the Newton-Kleinman iteration for a Riccati equation (Remark~\ref{rem:kleinman}).
\end{remark}

\subsection{Numerical experiments}
\label{subsec:disk}

We illustrate the complete procedure on the unit disk $\Omega := \{(\xi_1,\xi_2) \in \R^2 \ | \ \xi_1^2+\xi_2^2 <1\}$, on a problem in which the finite-dimensional state is bistable and has to follow a seasonal target, the noise is multiplicative and seasonal, and the criterion is an exponential utility:
\begin{equation}
    \label{control_circle}
    \left\{\begin{array}{l}
          \sup_{u} \ \E\Bigl[ \displaystyle\int_0^T\Bigl(U_\eta(t,X_t) - \int_{\partial\Omega}u_t^2\,\mathrm{d}S\Bigr)\mathrm{d}t \\[3mm]
          \hspace{5.5em} + c_T\,U_\eta(T,X_T) \Bigr], \\[3mm]
          \mathrm{d}X_t = \Bigl(b(X_t)+\kappa\tanh\Bigl(\displaystyle\frac{1}{c_{\mathrm{sat}}}\int_{\Gamma_y}\rho_t\,\mathrm{d}S \Bigr)\Bigr)\mathrm{d}t \\[3mm]
          \hspace{5.5em} +\sigma(t,X_t)\,\mathrm{d}W_t, \\[3mm]
          \partial_t\rho_t = \Delta \rho_t \ \text{ in }\Omega, \qquad \partial_\nu\rho_t = u_t \ \text{ on }\partial\Omega, \\[1mm]
          X_0=-x^*, \qquad \rho_0 = 0,
    \end{array}\right.
\end{equation}
where $b(x):=-x+\beta\tanh(\beta x)$ with $\beta>1$, $x^*$ is the positive stable equilibrium of $b$,
\[
\begin{aligned}
U_\eta(t,x) &:= -\frac1\eta\,e^{-\eta(\varepsilon(t)x-x^*)}, \\
\sigma(t,x) &:= \sigma_0\,s(t)\Bigl(\frac12+\tanh^2x\Bigr),
\end{aligned}
\]
with $\varepsilon(t):=\tanh\bigl(4\sin(2\pi t/P_r)\bigr)$, $s(t):=1+a_s\sin(2\pi t/P_s)$, $\Gamma_y:=\{(\cos\theta,\sin\theta) \ | \ 0<\theta<\theta_1\}$ is the arc of the boundary on which the distributed state is observed, and $\eta,\kappa,\sigma_0,c_{\mathrm{sat}},c_T,P_r,P_s>0$, $0\leq a_s<1$.

These data satisfy the assumptions of Section~\ref{sec:general}: $b$, the saturated coupling and $\sigma$ are Lipschitz (Assumption~\ref{hyp:lip-trace}); the rewards are non-positive and satisfy Assumption~\ref{hyp:reward} with $\theta_f=\eta$, since $|U_\eta(t,x)-U_\eta(t,x')|\leq e^{\eta x^*}\bigl(e^{\eta|x|}+e^{\eta|x'|}\bigr)|x-x'|$; and $\sigma$ is bounded and the drift grows linearly thanks to the saturation, so that the criterion is finite by Lemma~\ref{lem:expmoments}. With $A=\Delta$, $\mathcal{B}=\partial_\nu$, $\mathcal{T}=\gamma_0$ and $C\rho = \int_{\Gamma_y}\gamma_0\rho\,\mathrm{d}S$, the point that makes the disk convenient is that all the operators of the Galerkin scheme are explicit on the chosen bases: the eigenfunctions of the Neumann Laplacian $A_0=\Delta_N$ are given by Proposition~\ref{prop:disk} below, and, on the Fourier basis $\tau_0 = 1/\sqrt{2\pi}$, $\tau^c_m=\cos(m\theta)/\sqrt{\pi}$, $\tau^s_m=\sin(m\theta)/\sqrt{\pi}$ of $\Ltwo(\partial\Omega)$, the lifting operator is
\[
N_\lambda\tau^c_m(r,\theta) = \frac{I_m(\sqrt{\lambda}\,r)}{\sqrt{\lambda}\,I_m'(\sqrt{\lambda})}\,\frac{\cos(m\theta)}{\sqrt{\pi}},
\]
where $I_m$ is the modified Bessel function of the first kind, and similarly for $\tau_0$ and $\tau^s_m$. The matrix $M$ is then obtained by quadrature, and $\tilde N_\lambda=N_\lambda$ in Corollary~\ref{cor:N}.

\begin{proposition}[Neumann eigenfunctions of the disk]
\label{prop:disk}
For every $m\in\mathbb{N}$ and $k\in\mathbb{N}^*$, let $j'_{m,k}$ denote the $k$-th positive zero of the derivative $J_m'$ of the Bessel function $J_m$, and define $\mu_{m,k}=(j'_{m,k})^2$. The positive eigenvalues of $-\Delta_N$ are precisely the numbers $\mu_{m,k}$. The eigenvalue $0$ is simple, and an associated normalized eigenvector is $\varphi_{0,0}(r,\theta)=1/\sqrt{\pi}$. For $k\geq 1$, the radial eigenvectors are
\[
\varphi_{0,k}(r,\theta) = C_{0,k}J_0(j'_{0,k}r),
\]
whereas, for $m\geq 1$ and $k\geq 1$, two linearly independent eigenvectors associated with $\mu_{m,k}$ are
\[
\begin{aligned}
\varphi_{m,k}^{c}(r,\theta) &= C_{m,k}J_m(j'_{m,k}r)\cos(m\theta), \\
\varphi_{m,k}^{s}(r,\theta) &= C_{m,k}J_m(j'_{m,k}r)\sin(m\theta).
\end{aligned}
\]
Here, the constants $C_{0,k}$ and $C_{m,k}$ are chosen so that the corresponding eigenvectors have unit norm in $\Ltwo(\Omega)$.
\end{proposition}

The numerical experiment illustrates the successive components of the proposed approximation procedure: spectral truncation of the distributed state, computation of the lifting operator, numerical solution of the reduced HJB equation, and evaluation of the resulting feedback law. The parameters are gathered in Table~\ref{tab:disk-params}.

\begin{table*}[t]
    \centering
    \caption{Parameters of the experiment on the unit disk. The policy iteration parameters of the lines ``linear-quadratic benchmark'' are those of Section~\ref{subsec:lq-num}; the line ``disk'' gives the changes for the experiment on the disk.}
    \label{tab:disk-params}
    \begin{tabular}{llp{0.42\textwidth}}
        \hline
        & \textbf{Parameter} & \textbf{Value} \\
        \hline
        Model & horizon $T$, terminal weight $c_T$ & $5$, $1$ \\
        & initial conditions $x_0$, $\rho_0$ & $-x^*$, $0$ \\
        & double well $\beta$, wells $\pm x^*$ & $1.5$, $\pm1.463$ \\
        & period of the target $P_r$ & $4$ \\
        & observation arc $(0,\theta_1)$ & $\theta_1=\pi/3$ \\
        & $\kappa$, $c_{\mathrm{sat}}$ & $2.5$, $0.6$ \\
        & risk aversion $\eta$ & $1$ \\
        & noise level $\sigma_0$ & $0.3$, $0.45$, $0.6$ \\
        & seasonality $a_s$, $P_s$ & $0.5$, $2$ \\
        \hline
        Lifting & $\lambda$, $\alpha$ & $1$, $1$ \\
        & penalization $\delta$ & $10^{-1}$ \\
        \hline
        Truncation & eigenfunctions ($N=5$) & $\varphi_{0,0}$, $\varphi^{c}_{1,1}$, $\varphi^{s}_{1,1}$, $\varphi^{c}_{2,1}$, $\varphi^{s}_{2,1}$ \\
        & boundary basis ($L=5$) & $\tau_0$, $\tau^c_1$, $\tau^s_1$, $\tau^c_2$, $\tau^s_2$ \\
        \hline
        Policy iteration & networks $v_\theta$, $w_\vartheta$ & 3 hidden layers of 64 neurons, $\tanh$ \\
        & ansatz & $v_\theta(t,y) = g(x)+(T-t)\,\mathrm{NN}_\theta(t,y)$ ($\times10$ on the disk) \\
        & training points & $1024$ trajectories per iteration, mini-batches of $2048$ points \\
        & exploration level $\varepsilon_w$ & $1$ \\
        & linear-quadratic benchmark & $K=100$, $m_v=300$, $m_w=100$; Adam, learning rates $10^{-3}$ ($v$) and $3\cdot10^{-3}$ ($w$), divided by $10$ after $70$ iterations \\
        & disk & $K=80$ ($140$ for $\sigma_0=0.6$), $m_v=200$, $m_w=20$; Adam, learning rates $10^{-3}$ ($v$) and $2\cdot10^{-4}$ ($w$), divided by $10$ after $70\%$ of the iterations; initial policy $w^0$: linearized LQ feedback, fitted by regression; first evaluation with $10\,m_v$ steps; bounded policy $|w_j|\leq 10$; $100$ time steps per training trajectory; validation every $5$ iterations on $1000$ trajectories with an independent noise, and selection of the best policy \\
        \hline
        Benchmarks & PID gains $K_p$, $K_i$ & tuned by grid search on $\{0.5,1,2,4,8\}\times\{0,0.5,2\}$ \\
        & optimized open loop & $w(t)$ piecewise constant on $40$ intervals, Adam, $300$ steps, $1000$ trajectories per step \\
        \hline
        Simulation & Euler-Maruyama time step & $10^{-3}$ (Section~\ref{sec:lq}), $2\cdot10^{-3}$ (disk) \\
        & Monte Carlo trajectories & $10\,000$, with the same noise for all controllers \\
        \hline
    \end{tabular}
\end{table*}

\begin{figure*}[!t]
    \centering
    \includegraphics[width = 0.85\textwidth]{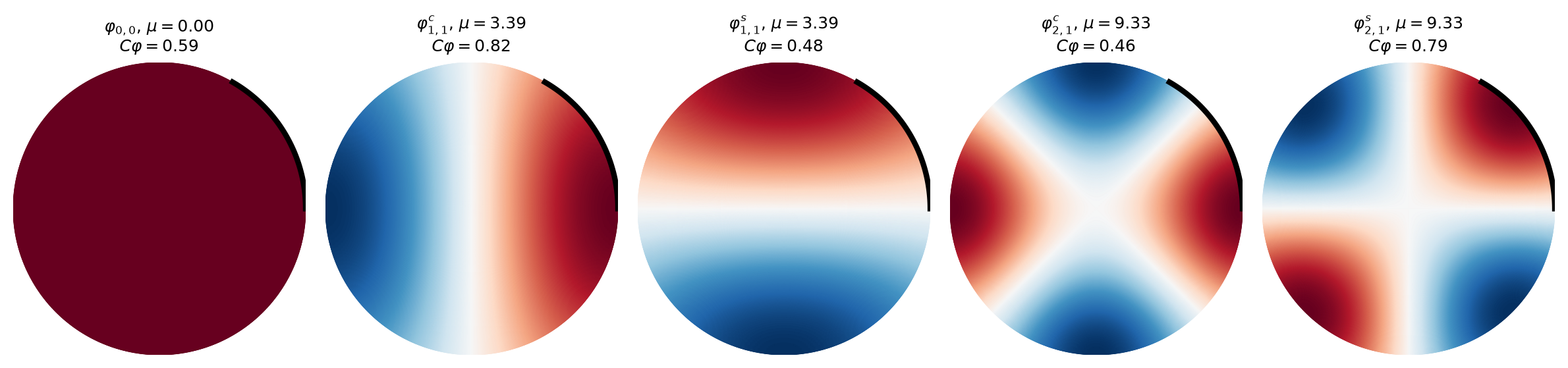}
    \caption{Neumann eigenfunctions retained in the Galerkin approximation, with their eigenvalues $\mu$ and their observations $C\varphi=\int_{\Gamma_y}\varphi\,\mathrm{d}S$; the black arc is the observation arc $\Gamma_y=\{0<\theta<\pi/3\}$. Since $\Gamma_y$ is not symmetric with respect to $\theta=0$, the sine modes are observed.}
    \label{fig:eigenfunctions}
\end{figure*}

The truncation (Figure~\ref{fig:eigenfunctions}) retains the constant mode and the cosine and sine modes of the first two angular frequencies, with $\mu_{1,1}\simeq3.390$ and $\mu_{2,1}\simeq9.328$, and the boundary basis contains the corresponding Fourier modes. Since $\int_0^{\theta_1}\cos(m\theta)\,\mathrm{d}\theta=\sin(m\theta_1)/m$ and $\int_0^{\theta_1}\sin(m\theta)\,\mathrm{d}\theta=(1-\cos(m\theta_1))/m$ do not vanish for $m=1,2$ and $\theta_1=\pi/3$, all the retained eigenfunctions and liftings have a non-zero observation $C\varphi_k$ and $CN_\lambda\tau_j$. This is not the case for an arc symmetric with respect to $\theta=0$: the sine modes are then unobserved, and, since $M$ only couples $\tau^s_m$ to $\varphi^s_{m,1}$, they are decoupled from $X$ and the optimal control does not use them. The reduced state $(x,r,q)$ has dimension $11$.

\begin{figure*}[!t]
    \centering
    \includegraphics[width = 0.95\textwidth]{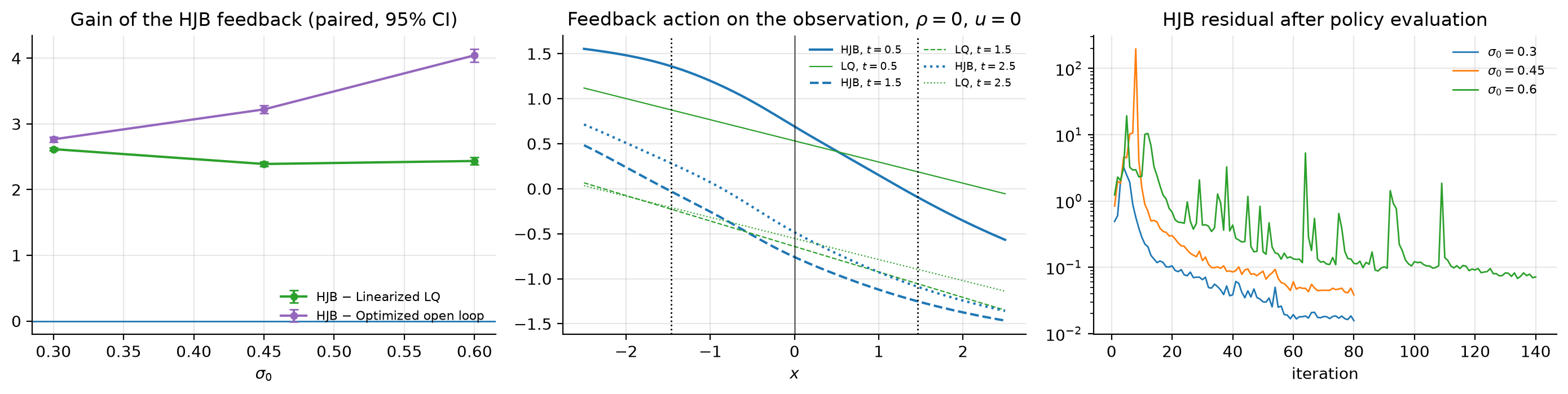}
    \caption{Left: gain of the HJB feedback on the linearized LQ feedback and on the optimized open-loop control as a function of the noise level, \textit{i.e.} mean of the paired difference of the criteria over the same $10\,000$ noise trajectories, with $95\%$ confidence intervals; the gain on the PID controller, larger than $50$, is given in Table~\ref{tab:mc_performance}. Middle: action of the feedback on the observation, $(CN_\lambda-M^\top C\varphi)\cdot w(t,x,\rho=0,u=0)$, for the HJB feedback and the linearized LQ feedback at $\sigma_0=0.45$; the dotted lines are $\pm x^*$. Right: HJB residual after each policy evaluation.}
    \label{fig:sigma}
\end{figure*}

\paragraph{Policy iteration.} Without precaution, the policy improvement step produces large controls in regions that the current policy has not yet visited, and the iteration diverges. We therefore initialize the policy with the linearized LQ feedback described below, bound the policy by $|w_j|\leq10$, and damp the improvement step by using few gradient steps with a small learning rate (Table~\ref{tab:disk-params}). Every five iterations, the penalized criterion of the current policy is estimated on $1000$ validation trajectories, with a noise independent of the one used for the final comparison, and the best policy is kept. During the first ten iterations, the validation criterion drops below that of the initial LQ policy, as the value function is still inaccurate; it then exceeds it at iterations $15$, $25$ and $45$ for $\sigma_0=0.3$, $0.45$ and $0.6$, and the best policy improves it from $-23.98$, $-24.74$ and $-25.94$ for the LQ policy to $-21.83$, $-22.85$ and $-24.15$. For $\sigma_0=0.6$, the budget of $80$ iterations was not sufficient, since the validation criterion was still below that of the LQ policy after $80$ iterations; with $140$ iterations, the best policy is that of iteration $90$. The HJB residual decreases from $0.5$--$1.2$ to $1.6\cdot10^{-2}$, $3.8\cdot10^{-2}$ and $7\cdot10^{-2}$, with isolated peaks for $\sigma_0=0.6$ (Figure~\ref{fig:sigma}, right), and the root-mean-square variation of the policy drops to $1$--$3\cdot10^{-2}$. These curves are numerical diagnostics, not a convergence result (Remark~\ref{rem:PI-convergence}). In practice, Algorithm~\ref{alg:final} is thus run for a fixed number of iterations instead of the stopping test, and the bound on $w$ amounts to a compact control set in \eqref{HJB_reduced}.

\begin{figure*}[!t]
    \centering
    \includegraphics[width = 0.95\textwidth]{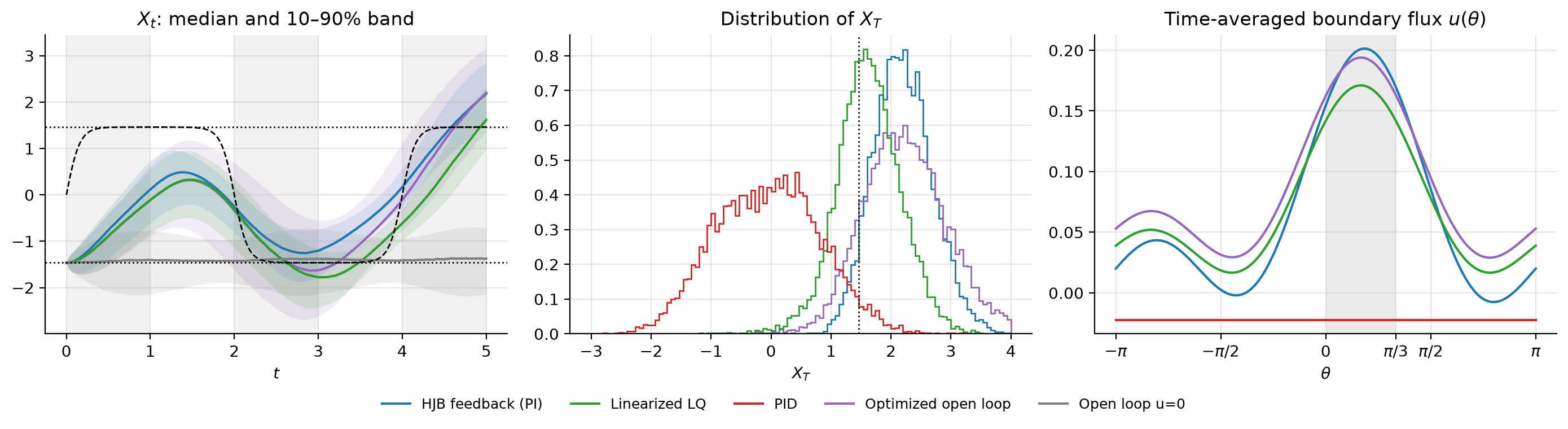}
    \caption{Closed loop on the disk for $\sigma_0=0.45$ ($10\,000$ trajectories, same noise for all controllers). Left: median of $X_t$ and band between the $10\%$ and $90\%$ quantiles; the dashed line is the reference $x_{\mathrm{ref}}(t)=\varepsilon(t)x^*$, the dotted lines are the equilibria $\pm x^*$, and the shaded intervals are the seasons of strong noise. Middle: distribution of $X_T$. Right: time-averaged boundary flux $u(\theta)$, with the observation arc $\Gamma_y$ shaded.}
    \label{fig:closed-loop}
\end{figure*}

\paragraph{Benchmark controllers.} We compare the policy iteration feedback with four benchmarks. The \emph{open loop} $u=0$ shows the uncontrolled behaviour. The \emph{optimized open-loop control} is the deterministic control $w(t)$, piecewise constant in time, that maximizes the penalized criterion of the reduced nonlinear problem, \textit{i.e.} the problem solved by the HJB equation, computed by stochastic gradient ascent through the Euler scheme; it is the best control that does not react to the noise, and the gap between the HJB feedback and this control measures the value of the feedback. The \emph{linearized LQ controller} is the standard tracking controller: the optimal feedback of the reduced problem linearized along the reference trajectory $x_{\mathrm{ref}}(t):=\varepsilon(t)x^*$, \textit{i.e.} with $b(x)$ replaced by $b(x_{\mathrm{ref}}(t))+b'(x_{\mathrm{ref}}(t))(x-x_{\mathrm{ref}}(t))$, $\tanh(c/c_{\mathrm{sat}})$ by $c/c_{\mathrm{sat}}$, $U_\eta(t,\cdot)$ by its second-order expansion at $x_{\mathrm{ref}}(t)$, and the noise by an additive noise. The linearized dynamics is time-varying, since $b'(x_{\mathrm{ref}}(t))$ changes sign when the target crosses the barrier, and the expanded utility has a linear term, so that the feedback is affine, $w=-K(t)y-k(t)$, where $K$ solves a matrix Riccati equation of dimension $1+N+L=11$ and $k$ a linear backward equation; it is applied to the nonlinear system. Its gain $K$ does not depend on the noise. It also initializes policy iteration. The \emph{PID controller}, the standard choice when no model is available, here without derivative action, applies a spatially uniform flux $u_t = \frac{1}{2\pi}\bigl(K_p e_t + K_i\int_0^te_s\,\mathrm{d}s\bigr)$, where $e_t := x_{\mathrm{ref}}(t)-X_t$ is the tracking error, with gains tuned by a grid search maximizing the Monte Carlo criterion; it only uses the output $X$ and cannot shape the angular profile of the flux. All the controllers are simulated with the same $10\,000$ noise trajectories, and all criteria are those of \eqref{control_circle}, without the penalization term.

\paragraph{Results.} Table~\ref{tab:mc_performance} and Figures~\ref{fig:closed-loop} and~\ref{fig:sigma} compare the controllers. Without control, $X$ stays in the left well, except for rare noise-induced transitions. The HJB feedback gives the best criterion for the three noise levels, and its gains are significant: the paired $95\%$ confidence intervals of the differences with the other controllers, computed on the same noise trajectories, are at most $0.1$ against the linearized LQ feedback and the optimized open-loop control (Figure~\ref{fig:sigma}, left), for differences between $2.4$ and $4.0$, and at most $0.6$ against the PID controller, for differences larger than $50$.

\textit{Strategy of the HJB feedback.} No controller completes the first switch: the first season is too short for the slow dynamics of the heat, and the median of $X_t$ reaches at most $0.49$ at $t\simeq1.4$ for the HJB feedback, and $0.33$ for the LQ feedback, before the target changes (Figure~\ref{fig:closed-loop}, left, for $\sigma_0=0.45$). The difference lies in the second and third seasons. The LQ feedback follows the target into the left well, where the median of $X_t$ goes down to $-1.77$, and only starts heating again at $t\simeq3.1$, so that the median crosses the barrier at $t\simeq4.3$. The HJB feedback stops at $-1.26$, starts heating at $t\simeq2.8$, and crosses the barrier at $t\simeq3.9$, before the target changes. It thus deliberately loses utility in the second season, $1.34$ with respect to the LQ feedback, to win $1.71$ in the first one, by heating $29\%$ more at its beginning, and $2.05$ in the last one and at the final time; the energy of the control is almost the same. This intertemporal trade-off, driven by the exponential utility, which makes a late switch very costly, and by the delay of the heat, is out of reach of a linear feedback: the LQ feedback is linearized along the target, and its model does not see that the barrier makes a late switch slow. The resulting terminal distribution is shifted beyond $x^*$, where the utility still increases (Figure~\ref{fig:closed-loop}, middle), and the standard deviation of the criterion is about $20\%$ smaller than with the LQ feedback.

\textit{Value of the nonlinear model and of the feedback.} The HJB feedback improves on the linearized LQ feedback by $2.6$, $2.4$ and $2.4$, \textit{i.e.} by $11\%$, $10\%$ and $10\%$ for $\sigma_0=0.3$, $0.45$ and $0.6$, and on the optimized open-loop control by $2.8$, $3.2$ and $4.0$, \textit{i.e.} by $12\%$, $13\%$ and $15\%$. The first gain does not depend much on the noise level: it comes from the nonlinearities of the model and of the criterion. The second one grows with the noise: the open-loop control cannot correct the trajectories that are late or early, and has to heat for the slowest ones, so that the median of $X_t$ overshoots up to $2.2$ at the final time. The PID controller fails: its uniform flux mostly feeds the constant mode of the heat, which has a zero eigenvalue and integrates the flux, so that larger gains make the closed loop unstable; the grid search selects the smallest gain, $(K_p,K_i)=(0.5,0)$, and only about half of the trajectories end in the right well.

\textit{Use of the sine modes.} The asymmetric observation arc makes the angular profile of the flux matter. The model-based controllers concentrate the flux on $\Gamma_y$, with a peak at $\theta\simeq0.58$ for the HJB feedback (Figure~\ref{fig:closed-loop}, right), and the sine modes carry $22$ to $25\%$ of the energy of the HJB control, $21$ to $22\%$ of that of the LQ control and $20\%$ of that of the open-loop control. With an arc symmetric with respect to $\theta=0$, these modes would not be used, since they would be decoupled from $X$.

\begin{table*}[!t]
    \centering
    \caption{Criterion of \eqref{control_circle} on the disk, without the penalization term: mean and $95\%$ confidence half-width over $10\,000$ trajectories, with the same noise for all controllers, and proportion of trajectories in the right well at the final time.}
    \label{tab:mc_performance}
    \begin{tabular}{lcccccc}
        \hline
        & \multicolumn{2}{c}{$\sigma_0=0.3$} & \multicolumn{2}{c}{$\sigma_0=0.45$} & \multicolumn{2}{c}{$\sigma_0=0.6$} \\
        Controller & criterion & $\mathbb{P}(X_T>0)$ & criterion & $\mathbb{P}(X_T>0)$ & criterion & $\mathbb{P}(X_T>0)$ \\
        \hline
        HJB feedback (PI) & $\mathbf{-20.72}\pm0.05$ & $1.000$ & $\mathbf{-21.78}\pm0.08$ & $1.000$ & $\mathbf{-22.98}\pm0.13$ & $0.999$ \\
        Linearized LQ & $-23.33\pm0.06$ & $1.000$ & $-24.17\pm0.10$ & $0.995$ & $-25.41\pm0.16$ & $0.981$ \\
        PID $(0.5,0)$ & $-72.81\pm0.24$ & $0.558$ & $-77.27\pm0.40$ & $0.481$ & $-83.69\pm0.62$ & $0.431$ \\
        Optimized open loop & $-23.48\pm0.07$ & $1.000$ & $-25.00\pm0.13$ & $0.998$ & $-27.02\pm0.20$ & $0.992$ \\
        Open loop $u=0$ & $-73.58\pm0.29$ & $0.000$ & $-77.17\pm0.50$ & $0.004$ & $-81.97\pm0.80$ & $0.043$ \\
        \hline
    \end{tabular}
\end{table*}

\section{Conclusion}
\label{sec:conclusion}

We have formalized the stochastic optimal boundary control of a parabolic system interconnected with a finite-dimensional diffusion within the infinite-dimensional framework of \citet{fabbri_stochastic_2017}, and proposed a numerical method that combines a variational lifting of the boundary input, a spectral reduction and policy iteration with neural networks. The truncation and lifting errors are controlled on the criterion and on the value function (Theorem~\ref{thm:trunc}, Corollaries~\ref{cor:value-trunc} and~\ref{cor:N}), and the penalization of the control does not change the value in the limit (Proposition~\ref{prop:delta}). On the unit disk, where the heat flux has to switch a bistable state between its two wells following a seasonal target, under an exponential utility and a seasonal multiplicative noise, the resulting feedback law directs the flux towards an asymmetric observation arc, uses all the retained angular modes, and gives the best criterion among the tested controllers. It improves by about $10\%$ on the tracking LQ feedback linearized along the target, through an intertemporal strategy that a linear feedback cannot reproduce: it gives up part of the utility in one season to prepare the next switch, which the barrier and the delay of the heat make slow. Its gain on the best open-loop control grows with the noise level, from $12\%$ to $15\%$, which shows that it reacts to the noise. The largest noise level required a longer training, which illustrates the cost of the method.

Several questions remain open: the uniqueness of the viscosity solution of the infinite-dimensional HJB equation when the coefficients depend on the trace of the distributed state; the rate of the error due to the restriction of the control to $L$ boundary modes and the error on the optimal feedback; experiments in higher dimension, with a noise acting on the distributed state, or on geometries where the eigenfunctions are computed numerically; the convergence of policy iteration with a degenerate noise and an unbounded drift, which falls outside the scope of \citet{kerimkulov2020exponential} (Remark~\ref{rem:PI-convergence}), see \citet{tran2025policyiterationexploratoryhamiltonjacobibellman} for the entropy-regularized case; and the extension to non-self-adjoint generators, for which finite-element Galerkin spaces could replace the eigenbasis.

\section*{Acknowledgements}
This project has received funding from the Agence Nationale de la Recherche (ANR) via grant PANOPLY ANR-23-CE48-0001-01.

\printcredits

\bibliographystyle{cas-model2-names}
\bibliography{references}

\end{document}